\documentclass[12pt,a4paper,reqno]{amsart}

\usepackage{geometry}
\usepackage{amssymb,amsmath,amsthm,mathrsfs}
\usepackage[scr=boondox]{mathalfa}
\usepackage{graphicx}
\usepackage{float}
\usepackage{colortbl}
\usepackage{enumerate}
\usepackage{upref}
\usepackage{stackrel}
\usepackage{enumitem}
\usepackage{bbm}
\usepackage[bbgreekl]{mathbbol}

\usepackage[bookmarks=false]{hyperref}
\usepackage[T2A,T1]{fontenc}
\DeclareSymbolFont{cyrillic}{T2A}{cmr}{m}{n}
\DeclareMathSymbol{\D}{\mathalpha}{cyrillic}{196}

\usepackage{accents}
    
\usepackage[colorinlistoftodos]{todonotes}

\usepackage{amsfonts} 
\DeclareMathSymbol{\shortminus}{\mathbin}{AMSa}{"39}

\usepackage{tikz}
\usetikzlibrary{arrows}
\usetikzlibrary{decorations.pathreplacing}

\usepackage{chngcntr}
\counterwithin{figure}{section}

\theoremstyle{plain}
\newtheorem{theorem}{Theorem}[section]
\newtheorem*{theorem*}{Theorem}
\newtheorem{lemma}[theorem]{Lemma}

\newtheorem{proposition}[theorem]{Proposition}
\newtheorem{corollary}[theorem]{Corollary}

\theoremstyle{definition}
\newtheorem{definition}[theorem]{Definition}

\newtheorem{condition}{Condition}

\theoremstyle{remark}
\newtheorem{remark}[theorem]{Remark}

\usepackage{enumitem}
\makeatletter
\def\namedlabel#1#2{\begingroup
   #2%
 \def\@currentlabel{#2}%
   \phantomsection\label{#1}\endgroup
}

\def\R{\ensuremath{\mathbb R}}
\def\N{\ensuremath{\mathbb N}}

\def\Z{\ensuremath{\mathbb Z}}
\def\I{\ensuremath{{\mathbbm{1}}}}

\def\C{\ensuremath{\mathcal C}}

\def\leb{{\rm Leb}}
\def\P{\ensuremath{\tilde{P_n}}}
\def\p{\ensuremath{\mathbb P}}

\def\O{\ensuremath{\mathcal O}}
\def\oo{\ensuremath{\mathscr o}}

\def\A{\ensuremath{\mathcal A^{(q)}}}
\def\AO{\ensuremath{\mathcal A^{(0)}}}

\def\X{\mathbf{X}}
\def\x{\mathbf{x}}

\def\V{\mathcal{V}}

\def\TT{\sigma}

\def\1{{\bf 1}}

\def\V{\mathcal{V}}
\def\W{\ensuremath{\mathscr W}}

\def\ie{{\em i.e.}, }

\def\E{\mathbb E}

\def\dist{\ensuremath{\text{dist}}}

\def\eps{\varepsilon}

\newcommand{\sminus}{\scalebox{0.6}[1.0]{$-$}}

\numberwithin{equation}{section}

\begin{document}

\title[Large Deviations for Heavy Tailed Observations]{Large Deviations for Heavy Tailed Observations along chaotic orbits}

\author[A. C. M. Freitas]{Ana Cristina Moreira Freitas}
\address{Ana Cristina Moreira Freitas\\ Centro de Matem\'{a}tica \&
Faculdade de Economia da Universidade do Porto\\ Rua Dr. Roberto Frias \\
4200-464 Porto\\ Portugal} \email{\href{mailto:amoreira@fep.up.pt}{amoreira@fep.up.pt}}
\urladdr{\url{http://www.fep.up.pt/docentes/amoreira/}}

\author[J. M. Freitas]{Jorge Milhazes Freitas}
\address{Jorge Milhazes Freitas\\ Centro de Matem\'{a}tica \& Faculdade de Ci\^encias da Universidade do Porto\\ Rua do
Campo Alegre 687\\ 4169-007 Porto\\ Portugal}
\email{\href{mailto:jmfreita@fc.up.pt}{jmfreita@fc.up.pt}}
\urladdr{\url{http://www.fc.up.pt/pessoas/jmfreita/}}

\author[M. Muhammad]{Mubarak Muhammad}
\address{Mubarak Muhammad\\ School of Mathematical Sciences, Hebei Normal University\\  No. 20, South Second Ring Road East, Shijiazhuang City, Hebei Province, 050024, China}
\email{\href{mailto:onlymuby@gmail.com}{onlymuby@gmail.com}}
\urladdr{\url{https://sites.google.com/view/mubarakmuhammad}}

\author[M. Todd]{Mike Todd}
\address{Mike Todd\\ Mathematical Institute\\
University of St Andrews\\
North Haugh\\
St Andrews\\
KY16 9SS\\
Scotland \\} \email{\href{mailto:m.todd@st-andrews.ac.uk }{m.todd@st-andrews.ac.uk }}
\urladdr{\url{https://mtoddm.github.io/}}

\date{\today}

\keywords{Large deviations, heavy-tailed distributions, functional limit theorems, clustering of extremes, extremal index, random walks, 
non-uniformly hyperbolic dynamical systems}
\subjclass[2010]{37A25, 37A50, 60F10,  60G70, 60F17, 37B20}


\begin{abstract}

We investigate large deviation bounds for \(\R^d\)-valued, jointly regularly varying random vectors that satisfy a mild condition controlling eternal clustering. These abstract results are further applied to obtain large deviation bounds for a broad class of dynamically generated stochastic processes, including those from non-uniformly hyperbolic systems.

\end{abstract}

\maketitle


\section{Introduction}

Given a stationary sequence of random variables $X_0, X_1, \ldots$, if the distribution of these is well behaved and if the variables are sufficiently independent then we expect the probability that the $n$-th average of these variables normalised by the mean is bounded away from 0 to decay exponentially, a standard large deviations (LD) theorem.  This can be seen in probability theory as well as in dynamical systems, where much of our focus here lies: in that case we consider a system $T:\mathcal{X} \to \mathcal{X}$ with a $T$-invariant probability measure $\mu$ and for an observable $\Psi:\mathcal{X} \to \R^d$, our observables are $\X_n= \Psi(T^nx)$ for a given $x\in \mathcal{X}$.  Cases where the distribution of $\X$ is sufficiently regular and the variables are sufficiently independent to give LD theorems (with $d=1$) include for example \cite{K90, Y90} in the uniformly hyperbolic case, where asymptotic independence is more straightforward, in the non-uniformly hyperbolic case in for example \cite{RY08, MN08}.  The second of these papers also considers some cases where the LD has is polynomial decay, due to the dependence of the variables.

Another source of non-exponential decay for LD is when the distribution of the random variables has a heavy tail.  The stochastic process literature on this topic is extensive, but we particularly mention \cite{H67, N69, N79, DH95, J97} here.    In the dynamical systems context, most of the focus so far has been on convergence to stable laws, rather than large deviations, with exceptions being the recent works \cite{IT24, IT26}. In the heavy-tailed setting, the extreme values and the large deviations are very closely related, since the sum of a finite number of variables can be dominated by one particularly large one.  The next question here is when these extreme values for the observable cluster together, considered in the context of  large deviations for stochastic processes in \cite{DH95, MW13, MW16} and in that and a more general context in for example \cite{BPS18}.   In this paper we exploit these perspectives, along with the recent work \cite{FFT25}, to prove large deviations type results for multidimensional heavy tailed observables with clustering with a theory that is particularly suited to application to dynamical systems. We emphasise that our approach is particularly amenable for application to non-uniformly hyperbolic dynamics and, in fact, to our knowledge, we provide the first large deviations results for heavy tailed observables under non-uniformly hyperbolic systems.

The stochastic processes results above use the theory of point processes and tail processes.  Applying the dynamical systems versions of this theory from \cite{FFT25}, our main result Theorem~\ref{thm:main} is an analogue of \cite[Theorem 3.1]{MW16} (see also \cite[Remark 3.4]{BPS18}).  This then has applications to more standard types of large deviation result in dynamical systems (Section~\ref{sssec:sum}) as well as suprema of random walks (Section~\ref{sssec:ranwalk}).  The main ingredients are a condition \eqref{cond:CT} which ensures that the clusters of extremes don't themselves cluster - comparable to the uniform anti-clustering condition (3.1) in \cite{MW16} and \cite[Assumption 1.1]{BPS18} - and the existence of an anchored tail process based on the tail process introduced in \cite{BS09}.  We note that while these conditions are largely local around the extremes, proving their existence can be done via more global properties, such as some decay of correlations properties. 

We are also interested in error terms for the convergence to our limit theorems, the main abstract result here being Theorem~\ref{thm:dyn_app}, where we consider the extreme for our observable to be taken on a periodic point.  We note that in the case where there is no clustering, this is analogous to \cite[Theorem 1.3]{IT24}, though the dynamical quantities in the error terms are not directly comparable.  In the final part of the paper we give a range of applications.  For simplicity we restrict to one-dimensional dynamical systems and observables, where we exhibit different types of periodic clustering behaviour both for uniformly hyperbolic dynamical systems and for non-uniformly hyperbolic examples, the latter of which involves an inducing argument.

\textit{Notation.} We will use Landau's big $\O$ and little $\oo$ notation.  Moreover for real number sequences $(a_n)_n, \ (b_n)_n$, the notation $a_n\sim b_n$ will mean $\lim_{n\to\infty} \frac{a_n}{b_n}=1$.   

\textit{Acknowledgements.} ACMF, JMF and MM were partially supported by CMUP, member of LASI, which is financed by national funds through FCT – Fundação para a Ciência e a Tecnologia, I.P., under the projects with reference UID/00144/2025 and associated DOI given by \href{https://doi.org/10.54499/UID/00144/2025}{https://doi.org/10.54499/UID/00144/2025}. ACMF and JMF also thank the hospitality of the Institute for Mathematical Science of the National University of Singapore, where part of the final writing was carried.  MT was partially supported by his EPSRC grant UKRI1120 and also thanks CMUP and the University of Porto for their support and hospitality. All authors were partially supported by the FCT project 2022.07167.PTDC. JMF acknowledges Alessio Corveddu for his helpful comments and suggestions on an earlier version of the paper.

\section{General Framework for Large Deviations}
In this section we consider \(\R^d\)-valued,  regularly varying random vectors generated by a dynamical system and which satisfy some weak dependence condition forbidding the concentration of clusters. We obtain a general mathematical formula for their large deviation bounds. These are given in Theorem~\ref{thm:main} in terms of a classes of functions $f$ and $f_\eps$.  In the following section, analogously to \cite{MW16}, we will use this to handle large deviations of sums and suprema of random walks in dynamical systems

\subsection{Framework and Hypothesis}

Consider a discrete time dynamical system \((\mathcal{X}, \mathcal{B}_{\mathcal{X}}, \mu, T)\), where \(\mathcal{X}\) is a compact manifold endowed with a norm \(\|\cdot\|\). Unless otherwise stated, we take this norm to be the standard Euclidean norm. The \(\sigma\)-algebra \(\mathcal{B}_{\mathcal{X}}\) consists of the Borel sets on \(\mathcal{X}\), and \(T: \mathcal{X} \to \mathcal{X}\) is a measurable transformation. The measure \(\mu\) is a probability measure that is invariant under \(T\), meaning that for any set \(B \in \mathcal{B}_{\mathcal{X}}\), we have \(\mu(T^{-1}(B)) = \mu(B)\).

Let \(\Psi: \mathcal{X} \to \mathbb{R}^d\) be a measurable observable function and define the stochastic process \((\X_n)_{n \in \mathbb{N}_0}\) by setting
\begin{equation}
\label{eq:dyn-stoch-proc}
\X_n = \Psi(T^n(x)) \quad \text{for each } n \in \mathbb{N}_0.
\end{equation}

Large values of \(\|\Psi(\cdot)\|\) indicate that the system has entered a neighbourhood of a given set \(\mathcal{M} \subset \mathcal{X}\), which has measure zero under \(\mu\). We formalise this notion as follows. Let \(\mathcal{M} \subset \mathcal{X}\) be our given maximal set, which must be such that \(\mu(\mathcal{M}) = 0\).  We assume that, on a neighbourhood of $\mathcal M$, 
\begin{equation}
\label{eq:dynamics-SP-norm}
\|\Psi(x)\|=g(\dist(x,\mathcal M)), \quad\text{where $\dist(x,\mathcal M)=\inf\{\dist(x,\zeta)\colon \;\zeta\in\mathcal M\}$.}
\end{equation}
where  \(g: [0, \infty) \to \overline{\R}\) is a strictly decreasing bijection in a neighbourhood of $0$, where it attains its global maximum and satisfies the following conditions: $g(0)=+\infty$ and there exists $\alpha>0$ such that
for all $y>0$
\begin{equation}\label{eq:def-g2}\displaystyle \lim_{s\to+\infty}
\frac{g^{-1}(sy)}{g^{-1}(s)}=y^{-\alpha}.\end{equation}

If we take, for example, $g(x)=x^{-1/\alpha}$, which satisfies \eqref{eq:def-g2}, if  the measure is sufficiently regular and the geometry of the maximal set $\mathcal M$ is simple (for example, $\mathcal M=\{\zeta\}$, for some $\zeta\in \mathcal X$), then the distribution of $\X_0$ is regularly varying (see \cite[Section~4]{LFFF16}). 

In fact, we will assume that this is always the case, namely, that $\X_0$ is \emph{regularly varying} with index $\alpha>0$, \ie there exists a non-null Radon measure $\nu$ on the Borel $\sigma$-algebra of $\overline{\R^d}_0:=\overline{\R^d}\setminus\{\mathbf 0\}$ such that for a sequence $(a_n)_{n\in\N}$ which can be chosen as 
$n\mu\left(\|\X_0\|>a_n\right)\sim 1,$ we have
\begin{equation}
\label{rv-x0}
n\mu\left(a_n^{-1}\X_0\in\cdot\right)\xrightarrow[]{v}\nu,\quad\mbox{with}\quad \nu(u\;\cdot)=u^{-\alpha}\nu(\cdot),\quad \text{for all $u>0$},
\end{equation}
where $\xrightarrow[]{v}$ denotes vague convergence. 
 Note that, in particular, we have $\lim_{n\to\infty}n\mu(\|\X_0\|>ua_n)=u^{-\alpha},$ for all $u>0$.

\subsubsection{Clustering transience condition}
The first of our main conditions controls the clustering of abnormally high observations. Essentially, while not forbidding clustering, we want to guarantee that the cluster does not last indefinitely. 

We start by introducing some notation. For $q\in\N$ and $u>0$ we define
\begin{equation*}
\label{eq:A-def}
\A_n(u)=\left\{\|\X_0\|>u a_n, \|\X_1\|\leq u a_n, \ldots, \|\X_q\|\leq u a_n\right\}.
\end{equation*}
We also set $\AO_n(u):=\left\{\|\X_0\|>u a_n\right\}$. 
Let $B\in\mathcal B_\mathcal X$ be an event. For some $s,\ell\in\N_0$, such that $\ell-1\geq s$, we define:
\begin{equation*}
\label{eq:W-def}
\mathscr{W}_{s,\ell}(B)=\bigcap_{i=s}^{\ell-1} T^{-i}(B^c).
\end{equation*}
We will write $\mathscr W_{s,\ell}^c(B):=(\mathscr W_{s,\ell}(B))^c$. We will also use the notation $\mathscr{W}_{\ell}(B)=\mathscr{W}_{0,\ell}(B)$.

We now introduce the clustering transience condition.
Consider the sequence  
$(r_n)_{n\in\N}$
of positive integers such that 
\begin{equation}
\label{eq:rn-sequence}
r_n\to\infty\quad \mbox{and}\quad  r_n = \oo(n).
\end{equation}
\renewcommand{\thecondition}{CT}
\begin{condition}\label{cond:CT} 
We say that the Clustering Transience (CT) condition
holds for the sequence $\X_0,\X_1,\X_2,\ldots$ if there exists a sequence $(r_n)_{n\in\N}$ satisfying \eqref{eq:rn-sequence} and such that
\begin{equation*}
\label{eq:D'}
\lim_{q\to\infty}\Delta^{(q)}(u):=\lim_{q\to\infty}\limsup_{n\rightarrow\infty}n\Delta^{(q)}_n(u):=\lim_{q\to\infty}\limsup_{n\rightarrow\infty}\,n\mu\left(\AO_n(u)\cap \mathscr W^c_{q+1,r_n}\left(\AO_n(u)\right)\right)
=0.
\end{equation*}
\end{condition}
This condition assures that the expected cluster size is controlled and is very much like the one introduced in \cite{S92} and the similar versions used in \cite{DH95,BS09,MW13,MW16,BPS18}, for example. All of these are all closely related to the original condition
$D'$ from Leadbetter, which actually forbade clustering, as did the ones in \cite{T10,T10a}. 

This condition is stronger than the version used in \cite{FFT25}, denoted there by $\D'$. Despite being harder to check in the dynamical context, essentially, the scope of applications we pursue here is not reduced and it has the advantage of allowing us to suppress some assumptions regarding the properties of the tail process that had to be assumed in \cite{FFT25} and obtain a finer control on the convergence rates. 

As explained in \cite[Section~3.1]{FFT25}, validity of condition $\D'$ (which is implied by \ref{cond:CT}) meant that clusters should occur inside blocks of length $r_n$, which is useful for cluster identification. It also motivates the following definition of the \emph{Extremal Index}, which measures the intensity of clustering and, in many situations, may be identified with the reciprocal of the average cluster size (see \cite{AFF20}):
\begin{equation}
\label{eq:EI}
\theta\colon=\lim_{q\to\infty}\theta_q\colon=\lim_{q\to\infty}\lim_{n\to\infty}\theta_{q,n}\colon=\lim_{q\to\infty}\lim_{n\to\infty}\frac{\mu\left(\A_n(u)\right)}{\mu\left(\AO_n(u)\right)}, \qquad u>0.
\end{equation}
Whenever the above double limit exists, we call $\theta$ the Extremal Index. The above formula goes back to O'Brien \cite{O87} and the double limit formulation appeared for example in \cite{P97, HV20, AFFT26}. 

\subsubsection{Cluster profiles and tail process}
The second main hypothesis pertains to the existence of the anchored tail process, which provides a rather complete description of the clustering profile. The tail process was introduced in \cite{BS09}, where it was proved that its existence is equivalent to the sequence  $\X_0,\X_1,\X_2,\ldots$ being \emph{jointly regularly varying} \footnote{A $k$-dimensional random vector $\mathbf X$ is said to be \emph{jointly regularly varying},  with index $\alpha>0$, if there exists a sequence of constants $(a_n)_{n\in\N}$ and a random vector $\mathbf \Theta$ with $\p(\|\mathbf \Theta\|=1)=1$, such that  
$$
n\p(\|\mathbf X\|>x a_n, \; \mathbf X/\|\mathbf X\|\in \cdot)\xrightarrow[n\to\infty]{w} x^{-\alpha}\p(\mathbf \Theta\in\cdot).
$$
where we are considering weak convergence of measures on $\mathbb S^{k-1}$, the unit sphere in $\R^k$. An $\R^d$-valued sequence $\mathbf X_0, \mathbf X_1,\ldots$ is said to be \emph{jointly regularly varying}, with index $\alpha>0$, if all the finite-dimensional vectors $(\mathbf X_k,\ldots, \mathbf X_\ell)$, $k\leq \ell\in\N_0$, are jointly regularly varying, with index $\alpha>0$.} (\cite[Theorem~2.1]{BS09}), which in the dynamical context is not natural to be assumed \emph{a priori}. Hence, as in \cite{FFT25}, we will assume the existence of the tail process (which can be checked directly for many systems and reasonable observables -- see  \cite[Appendix~D]{FFT25}). We will follow \cite[Section~3.3]{FFT25} closely, though as we assume that $g$ is of the type given in \eqref{eq:def-g2}, rather than the more general setting used in \cite{FFT25}, which motivated there the use of a transformed version of the tail process,  
thus making the exposition in some respects closer to \cite{BPS18}.

We recall that, under assumption \ref{cond:CT}, the information concerning the structure of the clusters is retained within each block of size $r_n$. We shall now normalise these blocks in the following manner, by defining for each one
$i< j\in\{0,\ldots,n\}$
\begin{equation}
\label{eq:block-def}
\mathbb X_{n}^{i,j}=\left(\frac{\X_{i}}{a_n},\ldots, \frac{\X_{j-1}}{a_n}\right), \quad \mathbb X_{n,i}:=\mathbb X_{n}^{(i-1)r_n,ir_n} 
\end{equation}
so that $\mathbb X_{n,i}$ denotes the $i$-th normalised block. 

We can now define the tail process.
\renewcommand{\thecondition}{TPE} 
\begin{condition}[Tail Process Existence]
We assume the existence of a process $(Y_j)_{j\in\Z}$, called the \emph{tail process}, such that: \begin{equation*} 
\label{Y-def} 
\mathcal L\left(\frac1 u \mathbb X_n^{r_n+s, r_n+t}\;\middle\vert\; \|\X_{r_n}\|>ua_n \right)\xrightarrow[n\to\infty]{}\mathcal L\left((Y_j)_{j=s,\dots,t}\right), \quad\text{for all $s<t\in\Z$ and all $u>0$},
\end{equation*}
where  $\mathcal L(\X)$ denotes the law of the random vector $\X$ and the convergence is in law. 
\end{condition}

\begin{remark}
As noted in \cite{FFT25}, since most our applications are to non-invertible systems, which means that $\X_0,\X_1,\X_2,\ldots$ is one-sided, we recentred by $r_n$ in order to obtain a bi-infinite sequence. Alternatively, we could have considered the natural extension to obtain a two-sided sequence to start with.
\end{remark}

The tail process has some nice properties, some of which had to be assumed in \cite{FFT25}, since we were dealing with a weaker clustering condition, there.
\begin{enumerate}

\item \label{spectral-process} the process $(\Theta_j)_{j\in\Z}$ given by $\Theta_j=\frac{Y_j}{\|Y_0\|}$ is independent of $\|Y_0\|$; 

\item \label{Y-infinity} $\lim_{|j|\to\infty} \|Y_j\|=0$ a.s.;

\item \label{positive-EI} $\p\left(\sup_{j\leq -1}\|Y_j\|\leq 1\right)>0$.

\end{enumerate}

\begin{remark}
\label{rem:tail-process-existence}
We remark that joint regular variation of  $(\X_j)_{j\in\Z}$ implies the existence of of the tail process $(Y_j)_{j\in\Z}$ (see \cite[Theorem~2.1]{BS09}) and also the independence of the respective polar decomposition stated in \eqref{spectral-process} (see \cite[Theorem~3.1]{BS09}). Moreover, one can prove that under Condition \ref{cond:CT} we have  that both \eqref{Y-infinity} and \eqref{positive-EI} hold, see \cite[Proposition~4.2]{BS09}. This means that unlike \cite{FFT25}, these properties need not to be checked in our applications here. 
\end{remark}

We finally define the anchored tail process by considering the canonical anchor used in \cite{BS09, BPS18}, which corresponds to conditioning on the fact that $Y_0$ is marking the beginning of a new cluster. \begin{definition}
\label{def:piling-process}
Assuming the existence of a sequence $(Y_j)_{j\in\Z}$ as above, we define the \emph{anchored tail process} $(Z_j)_{j\in\Z}$ as a sequence of random vectors satisfying 
$$
\mathcal L\left((Z_j)_{j\in\Z} \right)=\mathcal L\left((Y_j)_{j\in\Z}\;\middle\vert\; \sup_{j\leq -1}\|Y_j\|\leq 1\right),
$$
for which we find its polar decomposition by defining the random variable $L_Z$ and the process $(Q_j)_{j\in\Z}$ by
\begin{equation}
\label{eq:Z-polar}
L_Z= \sup_{j
\in\Z}\|Z_j\| \qquad Q_j=\frac{Z_j}{L_Z}.
\end{equation}
\end{definition}
The process $(Q_j)_{j\in\Z}$ will play a prominent role  as the limiting statements are expressed in terms of it.
\subsubsection{Sequence Space}
In order to handle these bi-infinite objects, we introduce the following space. Let $\V=\R^d$. Define
$$
l_0
=\left\{\mathbf{x}=(x_j)_j\in {\V}^{\Z}\colon\;\lim_{|j|\to\infty}\|x_j\|=0\right\},
$$
where for definiteness we are taking the usual Euclidean norm $\|\cdot\|$ in $\R^d$.
As in \cite{BPS18}, in $l_0$, we consider the supremum norm given by
$
\|\mathbf x\|_\infty=\sup_{j\in\Z}\|x_j\|,
$
and the complete metric defined on $l_0\setminus \{\mathbf 0\}$, where $\mathbf 0=(0)_j$,
\begin{equation}
\label{eq:d'-metric}
d'(\mathbf x,\mathbf y)=\left(\|\mathbf x-\mathbf y\|_\infty\wedge 1\right)\vee\left|\frac1{\|\mathbf x\|_\infty}-\frac1{\|\mathbf y\|_\infty}\right|.
\end{equation} 
Recall that $l_0\setminus \{\mathbf 0\}$ equipped with the metric $d'$ is a complete separable metric space. Note that we can embed $\cup_{n\in\N} \V^n$ into $l_0$ simply by adding a sequence of $0$'s before and after the $n$ entrances of any element of  $\V^n$. For example, 
$\mathbb X_{n}^{i,j}$ can be seen as an element of $l_0$ by identifying it with 
$\left(\ldots,0,0,\X_{i}/a_n,\ldots,\X_{j-1}/a_n,0,0,\ldots\right).
$

We define the quotient space $\tilde l_0=l_0/{\sim}$, where $\sim$ is the equivalence relation defined on $l_0$ by $\mathbf x\sim\mathbf y$ if and only if there exists $k\in\Z$ such that $\TT^k(\mathbf x)=\mathbf y$, where $\TT$ is the shift operator. 
Also let $\tilde \pi$ denote the natural projection from $l_0$ to $\tilde l_0$, which assigns to each element $\mathbf x$ of $l_0$ the corresponding  equivalence class $\tilde\pi(\mathbf x)=\tilde{\mathbf x}$ in $\tilde l_0$. Given any vector $v$ of $\V^m$, for some $m\in\N$, we write $\tilde\pi( v)$ for the projection of the natural embedding of $v$ into $l_0$ to the quotient space $\tilde l_0$. 

Consider the metric $\tilde d'$ in  $\tilde l_0\setminus\{\tilde{\mathbf 0}\}$  given by
\begin{align}
\label{eq:metric-d-prime-tilde}
\tilde d'(\tilde{\mathbf x},\tilde{\mathbf y})&=\inf\{d'(\mathbf x',\mathbf y')\colon\; \mathbf x'\in\pi^{-1}( \tilde{\mathbf x}),\; \mathbf y'\in \pi^{-1}(\tilde{\mathbf y})\}
=\inf\{d'(\TT^k(\mathbf x),\TT^m(\mathbf y))\colon\; k,m\in\Z \}.
\end{align}
This metric makes $\tilde l_0\setminus\{\tilde{\mathbf 0}\}$ a complete separable metric space. (See Lemma~2.1 and Lemma~6.1 of \cite{BPS18}).
\begin{remark}
Observe that a subset $B\in\tilde l_0\setminus\{\tilde{\mathbf 0}\}$ is bounded for $\tilde d'$ iff there exists $\varepsilon>0$ such that $\tilde{\mathbf x}\in B$ implies $\|\tilde{\mathbf x}\|_\infty>\varepsilon$.
\end{remark}

\subsection{Error terms}\label{subsec:error-terms}
One of our goals is to keep track of the error terms appearing in the large deviation estimates provided here. These error terms derive from the several asymptotics involved, namely, regarding on how fast the main term on \ref{cond:CT} goes to $0$, the accuracy of the formula for the Extremal Index and the speed of convergence to the tail process.   

In order to know which error terms are involved in each approximation and, ultimately, in the large deviation estimates, we collect all the error terms here and introduce a notation for each one, which will serve the purpose of providing future reference and cleaner presentation of the results.  

The statement of Condition \ref{cond:CT} already provides a notation for the respective error term, $\Delta^{(q)}_n(u)$. In some estimates below, we have a finer estimate for which we introduce the following notation:
 $$\tilde \Delta^{(q)}_n(u):=\mu\left(\A_n(u)\cap \mathscr W^c_{q+1,r_n}\left(\AO_n(u)\right)\right)\leq \Delta^{(q)}_n(u).$$
Recall that under \ref{cond:CT}, we have that $\lim_{q\to\infty}\limsup_{n\rightarrow\infty}n\Delta^{(q)}_n(u)=0$, for all $u>0$.

Regarding the Extremal Index formula approximation, we introduce the error term:
$$
\Upsilon^{q,n}(u):=\left|\theta_{q,n}-\theta\right|. 
$$
The existence of the Extremal Index, implies that $\lim_{q\to\infty}\lim_{n\rightarrow\infty}\Upsilon^{q,n}(u)=0$, for all $u>0$.

There will be several terms associated to the speed of convergence of the tail of the distribution of $\|X_0\|$ and relative to the sequence $(r_n)_{n\in\N}$ introduced in Condition \ref{cond:CT}. We will denote these terms with the letter $\Gamma$. 
\begin{align*}
\Gamma_1^{n}(u)&:=\left|n\mu(\AO_n(u))-u^{-\alpha}\right|\\
\Gamma_2^{q,n}(u)&:=q\frac{n}{r_n}\mu\left(\A_n(u)\right)
\end{align*}
Recall that by \eqref{rv-x0}, we have that $\lim_{n\to\infty}\Gamma_1^{n}(u)=0$, for all $u>0$.
Since moreover, $\mu\left(\A_n(u)\right)\leq \mu\left(\AO_n(u)\right)$ and recalling that $r_n\to\infty$, we clearly have that  $\lim_{n\to\infty}\Gamma_2^{q,n}(u)=0$, for all $q\in\N$ and $u>0$.

The last type of error terms pertain to the convergence associated to the existence of the tail process, which will break into two parts, one regarding to finite dimensional distributions and the other regarding the limit on the number of random variables involved (which is associated to $q$). Let $f\colon\tilde l_0\to\R$ be a function and let $\bar f^q\colon(\R^d)^{2q+1}\to\R$ be given by 
\begin{equation}
\label{eq:f-bar-q}
\bar f^q(\mathbb x)=f(\tilde\pi(\mathbb x)),
\end{equation} where we are considering the natural embedding of $\mathbb x:=(\x_{-q},\ldots,\x_{q})\in (\R^d)^{2q+1}$ in $l_0$, as above.
We define:
\begin{align*}
\Lambda_1^{q,n}(u,f)&\colon=\left|\E\left(\bar f^q(\mathbb X_n^{r_n-q,r_n+q+1}/u)\;\middle\vert\;\|\X_{r_n}\|>u a_n\right)- \E(\bar f^q(Y_{-q},\ldots,Y_{q}))\right|\\
\Lambda_2^{q}(u,f)&\colon=\left|\E\left(f(Y_{-q},\ldots,Y_{q})\right)-\E\left(f((Y_j)_{j\in\Z})\right) \right|
\end{align*}
As long as $f$ and $\bar f^q$ are regular enough to apply the continuous mapping theorem, then the existence of the tail process implies that $\lim_{n\to\infty}\Lambda_1^{q,n}(u,f)=0$, for all $q\in\N$ and $\lim_{q\to\infty}\Lambda_2^{q}(u,f)=0$, for all $u>0$.

\subsection{Properties of the anchored tail process}

In this section we collect the main properties of the anchored tail process which allow us to obtain the main results regarding large deviations.

The following lemma is an easy consequence of the definition of $\|Y_0\|$. 
\begin{lemma}
\label{lem:Y0}
The random variable $\|Y_0\|$ is supported on $[1,\infty)$ and its tail distribution is given by $\p(\|Y_0\|>y)=y^{-\alpha}$.
\end{lemma}
\begin{proof}
Using stationarity and \eqref{rv-x0}, it follows that for all $v\in[1,\infty)$,
\begin{align*}
\p(\|Y_0\|&>v)=\lim_{n\to\infty}\mu\left(\frac{\|\X_{r_n}\|}{ua_n}>v
\;\middle\vert\; \|\X_{r_n}\|>u a_n\right)\\
&=\lim_{n\to\infty}\mu\left(\|\X_{r_n}\|>vua_n
\;\middle\vert\; \|\X_{r_n}\|>ua_n\right)=
\frac{(vu)^{-\alpha}}{u^{-\alpha}}=v^{-\alpha}.
\end{align*}
\end{proof}
The next proposition shows the relevance of the role of the annuli $\A_n(u)$ introduced earlier.
\begin{proposition}
\label{prop:block}
Let $u>0$. We have
\begin{align}
\label{eq:upperbound1}
\left| \frac{n}{r_n}\mu\left(\W_{0,r_n}^c(\AO_n(u))\right)-n\mu(\A_n(u))\right|&\leq2\Gamma_2^{q,n}(u)+n\tilde\Delta^{(q)}_n(u),
\end{align}
Under condition  \ref{cond:CT}, the error terms vanish after taking the double limit.
\end{proposition}
\begin{proof}
The upper bound given in \eqref{eq:upperbound1}  follows from a simple adaptation of the proof of \cite[Proposition~3.11]{FFT25}. The final limiting statement follows from the limiting properties of the error terms given in Section~\ref{subsec:error-terms}.
\end{proof}

As a trivial corollary, we obtain:
\begin{corollary}
\label{cor:useful-limits}
We have
\begin{align*}
\left|\frac{n}{r_n}\mu(\W_{r_n}^c(\AO_n(u))-\theta u^{-\alpha}\right|&\leq 2\Gamma_2^{q,n}(u)+n\tilde\Delta^{(q)}_n(u)+\Gamma_1^{n}(u)+u^{-\alpha}\Upsilon^{q,n}(u)\\
\left|\frac{\mu(\W_{r_n}^c(\AO_n(u))}{r_n\mu(\AO_n(u))}-\theta\right|&\leq u^{\alpha}\left(2\Gamma_2^{q,n}(u)+n\tilde\Delta^{(q)}_n(u)\right)+\Upsilon^{q,n}(u).
\end{align*}
Under \ref{cond:CT}, taking the double limit $\lim_{q\to\infty}\limsup_{n\to\infty}\cdot$ of both error terms we obtain $0$.
\end{corollary}
The next lemma establishes a relationship between the Extremal Index and the tail process already observed in \cite{BS09}. For the proof with the weaker clustering separation assumption \ref{cond:CT}, we refer to \cite[Lemma~3.13]{FFT25}, with the necessary adaptations.
\begin{lemma}
\label{lem:EI-tail}
Recalling the definition of the Extremal Index given in \eqref{eq:EI}, we have that under \ref{cond:CT}
$$
\theta=\p\left(\sup_{j\geq 1}\|Y_j\|\leq 1\right)=\p\left(\sup_{j\leq -1}\|Y_j\|\leq 1\right).
$$
\end{lemma}
Given $\eps>0$ and $\tilde{\mathbf x}\in\tilde l_0$, we define the truncation of $\tilde{\mathbf x}$ at level $\eps$ as $\tilde{\mathbf x}_{\eps}:=\tilde\pi\left((x_i\I_{\|x_i\|>\eps})_{i\in\Z}\right)$, where $(x_i)_{i\in\Z}\in\tilde\pi^{-1}(\tilde{\mathbf x})$. Note that given $\tilde{\mathbf x}\in\tilde l_0$, then $\tilde d'(\tilde{\mathbf x},\tilde{\mathbf x}_{\eps})\leq \eps$, and moreover, if $\|\tilde{\mathbf x}\|_\infty>\eps$ then $\|\tilde{\mathbf x}\|_\infty=\|\tilde{\mathbf x}_{\eps}\|_\infty$.
For some $f\colon\tilde l_0\to\R$, we define $f_\eps\colon\tilde l_0\to\R$, by 
\begin{equation}
\label{eq:f-eps}
f_\eps(\tilde{\mathbf x}):=f(\tilde{\mathbf x}_{\eps}).
\end{equation}  

For particular choices of $f$, see Section~\ref{ssec:functionals}.

\begin{proposition}
\label{prop:main-limit}
Let $f\colon\tilde l_0\to\R$ be bounded and define $f_\eps\colon\tilde l_0\to\R$ by \eqref{eq:f-eps}. We have  
\begin{multline*}
\left|\E\left(f_\eps\left(\mathbb X_n^{0,r_n}/u\right)\;\middle\vert\;\mathscr{W}^c_{r_n}(\AO_n(u))\right)-\E\left(f_\eps\left((Z_j)_{j\in\Z}\right)\right)\right|\\ 
\lesssim \frac{\|f\|_\infty u^\alpha}{\theta} \left(2 \Gamma_2^{q,n}(u)+(n\tilde\Delta^{(q)}_n(u)+n\Delta^{(q)}_n(u))\right) +\frac{\|f\|_\infty u^{\alpha}}{\theta^2}\left(2\Gamma_2^{q,n}(u)+n\tilde\Delta^{(q)}_n(u)\right)\\
+\frac{\|f\|_\infty}{\theta^2}\Upsilon^{q,n}(u)+\theta^{-1}\left(\Lambda_1^{q,n}(u,h_\eps)+\Lambda_2^{q}(u,h_\eps)\right), 
\end{multline*}
where $h_\eps(\tilde\x)=f_\eps(\tilde \x)\I_{\sup_{j\leq-1}\|x_j\|\leq 1}$, with $\tilde \x=\tilde \pi((x_j)_{j\in\Z})$ and $\bar h_\eps^q$ is defined as in \eqref{eq:f-bar-q}.
Assuming that $f$ is continuous, Condition \ref{cond:CT} holds and that both the Extremal Index and the tail process are well defined, then all the error terms vanish after taking the double limit.
 \end{proposition}
\begin{proof}
In order to simplify the notation, whenever possible, we will suppress the dependence on $u$ from $\AO_n(u)$ by writing $\AO_n$. Decomposing the event $\mathscr{W}^c_{r_n}(\AO_n)$ with respect to the first time that $\AO_n$ has occurred between $0$ and $r_n-1$, we have
$$
\E\left(f_\eps\left(\mathbb X_n^{0,r_n}/u\right)\I_{\mathscr{W}^c_{r_n}(\AO_n)}\right)=\sum_{i=0}^{r_n-1}\E\left(f_\eps\left(\mathbb X_n^{0,r_n}/u\right)\I_{\mathscr{W}_{i}(\AO_n)}\I_{T^{-i}(\AO_n)}\right).
$$
Define $B_{n,i}:=\E\left(f_\eps\left(\mathbb X_n^{0,r_n}/u\right)\I_{\mathscr{W}_{i}(\AO_n)}\I_{T^{-i}(\AO_n)}\right)$. Now, we neglect the first $q$ and the last $q$ observations from the time interval between $0$ and $r_n-1$ and keep track of the error produced:
\begin{equation}
\label{eq:estimate1}
\left|\E\left(f_\eps\left(\mathbb X_n^{0,r_n}/u\right)\I_{\mathscr{W}^c_{r_n}(\AO_n)}\right)-\sum_{i=q}^{r_n-1-q}B_{n,i}\right|\leq 2\|f\|_\infty q \mu(\A_n).
\end{equation}
We introduce $D_{n,i}:=\E\left(f_\eps\left(\mathbb X_n^{i-q,i+q+1}/u\right)\I_{\mathscr{W}_{i-q,i}(\AO_n)}\I_{T^{-i}(\AO_n)}\right)$. Next, we estimate the error produced by replacing $B_{n,i}$ by $D_{n,i}$. For that purpose, we start by noting that
$$
\left(\mathscr{W}_{i-q,i}(\AO_n)\cap T^{-i}(\AO_n)\right)\setminus\left(\mathscr{W}_{0,i}(\AO_n)\cap T^{-i}(\AO_n)\right)\subset \mathscr{W}^c_{0,i-q}(\AO_n)\cap\mathscr{W}_{i-q,i}(\AO_n)\cap T^{-i}(\AO_n).
$$
Morover, since $\eps\leq1$
\begin{align*}
\Big\{f_\eps\left(\mathbb X_n^{0,r_n}/u\right)&\I_{\mathscr{W}_{i}(\AO_n(u))}\I_{T^{-i}(\AO_n(u))}\neq f_\eps\left(\mathbb X_n^{i-q,i+q+1}/u\right)\I_{\mathscr{W}_{i-q,i}(\AO_n(u))}\I_{T^{-i}(\AO_n(u))}\Big\}\\
&\subset \left(\mathscr{W}^c_{0,i-q}(\AO_n(\eps u))\cup\mathscr{W}^c_{i+q+1,r_n}(\AO_n(\eps u))\right)\cap\mathscr{W}_{i-q,i}(\AO_n(u))\cap T^{-i}(\AO_n(u))\\
&\subset \left(\mathscr{W}^c_{0,i-q}(\AO_n( u))\cup\mathscr{W}^c_{i+q+1,r_n}(\AO_n(u))\right)\cap\mathscr{W}_{i-q,i}(\AO_n(u))\cap T^{-i}(\AO_n(u))
\end{align*}
Now, by stationarity we have 
\begin{align*}
\mu\Big(\mathscr{W}^c_{0,i-q}(\AO_n)\cap&\mathscr{W}_{i-q,i}(\AO_n)\cap T^{-i}(\AO_n)\Big)=\sum_{t=q+1}^i\mu\left(\AO_n\cap\mathscr{W}_{1,t}(\AO_n)\cap T^{-t}(\AO)\right)\\
&=\mu\left(\AO_n\cap\mathscr{W}_{1,q+1}(\AO_n)\cap \mathscr{W}^c_{q+1,i+1}(\AO)\right)= \tilde\Delta^{(q)}_n(u)
\end{align*}
and
\begin{align*}
\mu\Big(\mathscr{W}_{i-q,i}(\AO_n)&\cap T^{-i}(\AO_n)\cap\mathscr{W}^c_{i+q+1,r_n}(\AO_n(u))\Big)\leq\mu\left(\AO_n\cap \mathscr{W}^c_{q+1,r_n-i}(\AO) \right)= \Delta^{(q)}_n(u)
\end{align*}
It follows that
\begin{equation}
\label{eq:estimate2}
\left|\sum_{i=q}^{r_n-q-1}B_{n,i} -\sum_{i=q}^{r_n-q-1}D_{n,i}\right|\leq \|f\|_\infty(r_n-2q)(\tilde\Delta^{(q)}_n(u)+\Delta^{(q)}_n(u))
\end{equation}
Note that by stationarity again, all the $D_{n,i}$ can be rewritten as:
$$
D_{n,i}=\E\left(f_\eps\left(\mathbb X_n^{r_n-q,r_n+q+1}/u\right)\I_{\mathscr{W}_{r_n-q,r_n}(\AO_n)}\I_{T^{-r_n}(\AO_n)}\right)=\E\left(\bar h_\eps^q(\mathbb X_n^{r_n-q,r_n+q+1}/u)\I_{T^{-r_n}(\AO_n)}\right).
$$
Define 
$$P_n:=
\E\left(h_\eps^q(\mathbb X_n^{r_n-q,r_n+q+1}/u)\;\middle\vert\;\|\X_{r_n}\|>u a_n\right).$$ 
Using \eqref{eq:estimate1}, \eqref{eq:estimate2} and Corollary~\ref{cor:useful-limits}, we have
\begin{align*}
\Bigg|\E&\left(f_\eps\left(\mathbb X_n^{0,r_n}/u\right)\;\middle\vert\;\mathscr{W}^c_{r_n}(\AO_n)\right)-\tfrac{r_n\mu\left(\AO_n\right)}{\mu\left(\mathscr{W}^c_{r_n}(\AO_n)\right)}P_n\Bigg| \\ &
\leq\frac{\|f\|_\infty}{\mu\left(\mathscr{W}^c_{r_n}(\AO_n)\right)} \left(2q\mu(\A_n)+(r_n-2q)(\tilde\Delta^{(q)}_n(u)+\Delta^{(q)}_n(u))\right)\\
&\leq \frac{\|f\|_\infty u^\alpha}{\theta} \left(2 \Gamma_2^{q,n}(u)+(n\tilde\Delta^{(q)}_n(u)+n\Delta^{(q)}_n(u))\right).
\end{align*}
Let $Q=\E\left(\bar h_\eps^q(Y_{-q},\ldots,Y_q)\right)$ and observing that $\theta^{-1}\E(h_\eps((Y_j)_{j\in\Z})=\E\left(f_\eps\left((Z_j)_{j\in\Z}\right)\right)$, we have
\begin{align*}
\Big|\tfrac{r_n\mu\left(\AO_n\right)}{\mu\left(\mathscr{W}^c_{r_n}(\AO_n)\right)}&P_n-\E\left(f_\eps\left((Z_j)_{j\in\Z}\right)\right)\Big|\leq \left|\tfrac{r_n\mu\left(\AO_n\right)}{\mu\left(\mathscr{W}^c_{r_n}(\AO_n)\right)}P_n-\theta^{-1}P_n\right|+\theta^{-1}\left|P_n-Q\right|\\&+\theta^{-1}\left|Q-\E(h_\eps((Y_j)_{j\in\Z})\right|\\
&\leq \frac{\|f\|_\infty}{\theta^2}\left(\Upsilon^{q,n}(u)+u^{\alpha}\left(2\Gamma_2^{q,n}(u)+n\tilde\Delta^{(q)}_n(u)\right)\right)+\theta^{-1}\left(\Lambda_1^{q,n}(u,h_\eps)+\Lambda_2^{q}(u,h_\eps)\right).
\end{align*}
The vanishing of the error terms under the double limit follows as discussed in Section~\ref{subsec:error-terms}, as long as the regularity conditions assumed for the $\Lambda$ terms are verified. For that purpose, we start  by observing that
since $(Y_j)_{j\in\Z}$ has only finitely many components larger than $\eps$, a.s., then $h_\eps(\tilde\pi(Y_{-q},\ldots,Y_{q}))=h_\eps((Y_j)_{j\in\Z})$ for $q$ sufficiently large, which means that $\lim_{q\to\infty}\Lambda_2^{q}(u,h_\eps)=0$, a.s. 

Assuming that $f$ is continuous, 
then $\bar h^q_\eps$ is continuous except except possibly at $H_\eps=\{(\textbf x_{-q}\ldots\textbf x_q)\colon \|\mathbf x_i\|=\eps \;\text{or}\; \|\mathbf x_i\|=1\;\text{for some}\,i=-q,\ldots,q\}$. Since the distribution of $\|Y_0\|$ is atomless and gives rise to an independent polar decomposition of $(Y_j)_{j\in\Z}$, then $\lim_{n\to\infty}\Lambda_1^{q,n}(u,h_\eps)=0$ by the existence of the tail process and the continuous mapping theorem.
\end{proof}

We define the polar decomposition of $\tilde l_{0}\setminus\{\tilde{\mathbf 0}\}$ by letting $\mathbb S=\{\tilde \x\in \tilde l_0\colon \|\tilde \x\|_\infty=1\}$ and defining the map 
\begin{align}
\hbar \colon \tilde l_0\setminus\{\tilde{\mathbf 0}\}&\longrightarrow \R^+\times \mathbb S \nonumber\\
\tilde \x &\mapsto \left(\|\tilde  \x\|_\infty, \frac{\tilde \x}{\|\tilde \x\|_\infty}\right).
\label{eq:psi.def}
\end{align}
We define $\tilde{\mathbf Q}:=\tilde\pi((Q_j)_{j\in\Z})$ and observe that $\hbar(\tilde\pi((Z_j)_{j\in\Z}))=(L_Z,\tilde{\mathbf Q}).$

Adapting the argument of \cite[Corollary~3.15]{FFT25}, one can prove the following corollary giving the independence of the polar decomposition of the anchored tail process.
\begin{corollary}
\label{cor:spectral-independence}
Under the assumptions of Proposition~\ref{prop:main-limit}, we have that $L_Z$ and the process $(Q_j)_{j\in\Z}$ defined in \eqref{eq:Z-polar} satisfy
\begin{enumerate}

\item $L_Z$ has the same distribution as $U^{-\frac1\alpha}$ where $U$ is uniformly distributed on $[0,1]$;

\item $L_Z$ and $\tilde{\mathbf Q}$ are independent.

\end{enumerate}
\end{corollary}

We define the measure $\eta$ on $\tilde l_{0}\setminus\{\tilde{\mathbf 0}\}$ given by $\eta=\theta(d(-y^{-\alpha})\times\p_{\tilde {\mathbf Q}} )\circ\hbar$, where $\p_{\tilde{\mathbf Q}}$ is the distribution of $\tilde{\mathbf Q}$.

\subsection{Large deviations estimates}

We can now state our main result. 

\begin{theorem}\label{thm:main} Let \(f:\tilde\ell_0 \to \R \) be a bounded measurable, and a.e continuous function w.r.t \(\eta\) such that $f(\tilde{\mathbf 0})=0$ 
and let $f_\eps$ be as in \eqref{eq:f-eps}. Let $\X_0,\X_1, \ldots$ be a dynamically defined stationary stochastic process as in \eqref{eq:dyn-stoch-proc}, which is regularly varying, namely, \eqref{rv-x0} holds for some $\alpha>0$. Assume that Condition \ref{cond:CT} holds and that both the Extremal Index and the tail process are well defined, then
    \begin{align*}\Bigg|\frac{\mathbb{E}\left(f_\eps\left(\frac{X_0}{a_n},...,\frac{X_{r_n}}{a_n}\right)\right)}{r_n\mu(\|X_0\|>a_n)}& -\theta\int_0^{\infty}\mathbb{E}\left(f_\eps(y\tilde{\mathbf Q})\right)\alpha y^{-\alpha-1}dy\Bigg|
    \leq  \|f\|_\infty\left(\Gamma_1^n(\eps)+\eps^{-\alpha}\Gamma_1^n(1)\right)\\
    &\quad+ \eps^{-\alpha}\|f\|_\infty(1+\theta^{-1})\Upsilon^{q,n}(\eps) + \eps^{-\alpha}\left(\Lambda_1^{q,n}(\eps,h_\eps)+\Lambda_2^{q}(\eps,h_\eps)\right)\\
&\quad +\|f\|_\infty \left((4+2\theta^{-1}) \Gamma_2^{q,n}(\eps)+((2+\theta^{-1})n\tilde\Delta^{(q)}_n(\eps)+n\Delta^{(q)}_n(\eps))\right),    \end{align*}
where $h_\eps$ is given as in Proposition~\ref{prop:main-limit}.
\end{theorem}

To see specific useful choices of $f$ here, see Section~\ref{ssec:functionals}.

\begin{proof}
We start by noting that 
\begin{align*}
\frac{\mathbb{E}\left(f_\eps\left(\mathbb X_n^{0,r_n}\right)\right)}{r_n\mu(\|X_0\|>a_n)}&=\frac{\mathbb{E}\left(f_\eps\left(\mathbb X_n^{0,r_n}\right)\I_{\mathscr W_{r_n}^c(\AO_n(\eps))}\right)}{r_n\mu(\|X_0\|>a_n)}\\
&=\frac{\mu(\|X_0\|>\eps a_n)}{\mu(\|X_0\|>a_n)}\frac{\mu(\mathscr W_{r_n}^c(\AO_n(\eps)))}{r_n\mu(\|X_0\|>\eps a_n)}\E\left(f_\eps\left(\mathbb X_n^{0,r_n}\right)\;\middle\vert\;\mathscr W_{r_n}^c(\AO_n(\eps))\right).
\end{align*}
It follows that
\begin{align*}
&\Bigg|\frac{\mathbb{E}\left(f_\eps\left(\mathbb X_n^{0,r_n}\right)\right)}{r_n\mu(\|X_0\|>a_n)}-\eps^{-\alpha}\theta\E\left(\eps(Z_j)_{j\in\Z}\right)\Bigg|\leq\|f\|_\infty\left|\frac{\mu(\|X_0\|>\eps a_n)}{\mu(\|X_0\|>a_n)}-\eps^{-\alpha}\right|\\
&+\eps^{-\alpha}\|f\|_\infty\left|\frac{\mu(\mathscr W_{r_n}^c(\AO_n(\eps)))}{r_n\mu(\|X_0\|>\eps a_n)}-\theta\right|+\theta\eps^{-\alpha}\left|\E\left(f_\eps\left(\mathbb X_n^{0,r_n}\right)\;\middle\vert\;\mathscr W_{r_n}^c(\AO_n(\eps))\right)-\E\left(\eps(Z_j)_{j\in\Z}\right)\right|\\
&\leq \|f\|_\infty\left(\Gamma_1^n(\eps)+\eps^{-\alpha}\Gamma_1^n(1)\right)+\|f\|_\infty \left(2\Gamma_2^{q,n}(\eps)+n\tilde\Delta^{(q)}_n(\eps)\right)+\eps^{-\alpha}\|f\|_\infty\Upsilon^{q,n}(\eps) + \\
&\quad +\|f\|_\infty \left(2 \Gamma_2^{q,n}(\eps)+(n\tilde\Delta^{(q)}_n(\eps)+n\Delta^{(q)}_n(\eps))\right) +\frac{\|f\|_\infty }{\theta}\left(2\Gamma_2^{q,n}(\eps)+n\tilde\Delta^{(q)}_n(\eps)\right)\\
&\quad+\frac{\eps^{-\alpha}\|f\|_\infty}{\theta}\Upsilon^{q,n}(\eps)+\eps^{-\alpha}\left(\Lambda_1^{q,n}(\eps,h_\eps)+\Lambda_2^{q}(\eps,h_\eps)\right)
\end{align*}
where we used Proposition~\ref{prop:main-limit}, for the third term on the right of the first inequality.

The identity $\eps^{-\alpha}\theta\E\left(\eps(Z_j)_{j\in\Z}\right)=\theta\int_0^{\infty}\mathbb{E}\left(f_\eps(y\tilde{\mathbf Q})\right)\alpha y^{-\alpha-1}dy$ follows from the independence of $L_Z$ and $\tilde{\mathbf Q}$ and the properties of $f_\eps$, as in \cite[Corollary~3.15]{FFT25} or in \cite[Lemma~3.3]{BPS18}.
\end{proof}

Following \cite[Theorem~4.4]{DH95}, we can rewrite the previous theorem in the following more classical form.

\begin{corollary}
Let $(b_m)_{m\in\N}$ be such that
\begin{equation}
\label{eq:Lambda-def}
\lim_{m\to\infty}m\mu\left(\|\X_0\|>b_m\right)=0.
\end{equation}
 Define 
 $$
 n(m)=\left\lfloor\frac{1}{\mu\left(\|\X_0\|>b_m\right)}\right\rfloor, \qquad \text{for}\quad m\geq 1
 $$
and assume that $r_{n(m)}=m$. Then under the same assumptions of Theorem~\ref{thm:main}, we have
\begin{align*}
\Bigg|&\frac{\mathbb{E}\left(f_\eps\left(\frac{X_0}{b_m},...,\frac{X_{m}}{b_m}\right)\right)}{m\mu(\|X_0\|>b_m)} -\theta\int_0^{\infty}\mathbb{E}\left(f_\eps(y\tilde{\mathbf Q})\right)\alpha y^{-\alpha-1}dy\Bigg|
    \leq  \|f\|_\infty\left(\Gamma_1^{n(m)}(\eps)+\eps^{-\alpha}\Gamma_1^{n(m)}(1)\right)\\
    &\quad+ \eps^{-\alpha}\|f\|_\infty(1+\theta^{-1})\Upsilon^{q,n(m)}(\eps) + \eps^{-\alpha}\left(\Lambda_1^{q,n(m)}(\eps,h_\eps)+\Lambda_2^{q}(\eps,h_\eps)\right)\\
&\quad +\|f\|_\infty \left((4+2\theta^{-1}) \Gamma_2^{q,n(m)}(\eps)+((2+\theta^{-1})n(m)\tilde\Delta^{(q)}_{n(m)}(\eps)+n(m)\Delta^{(q)}_{n(m)}(\eps))\right),    \end{align*}

\end{corollary}

\begin{proof}
If necessary, we redefine $a_n$ so that $a_{n(m)}=b_m$. Observing that $$\lim_{m\to\infty}n(m)\mu\left(\|\X_0\|>a_{n(m)}\right)=1,$$ the result follows at once from Theorem~\ref{thm:main}.
\end{proof}

\section{Large deviations for dynamical systems with heavy tailed observables}
\label{sec:applications_setup}
Theorem~\ref{thm:main} provides numerous applications to dynamical systems, which we give the theory for in this section. 

We will start by laying out the connections between the several estimates appearing in the theorem and the intrinsic properties of the system, by expressing them in terms of dynamical quantities that hopefully provide a more transparent interpretation of the contribution of each error term, the main result being Theorem~\ref{thm:dyn_app}. Then we will explore different types of large deviation statements that we can derive from the general formulation of the theorem, namely, to study sums of heavy tailed multivariate observables and suprema of random walks. Other functionals could also be considered here, but to balance interest and brevity, we chose these applications.  The next section will then apply this theory to specific examples.

\subsection{Connections between the error terms and dynamical quantities}
\label{subsec:error-dynamics}

In order to illustrate the quantities that can possibly affect the different error terms we will consider a general scenario where we have clustering of high observations associated to a periodic point. The systems, the observable and the setting considered below are by no means the most general possible. Our aim is instead to provide intuition for the various estimates involved, and we therefore favour a balance between generality and simplicity.

We assume that the phase space $\mathcal X$ is a $d$-dimensional manifold, which for the sake of simplicity, at least locally, we consider to be a piece of $\R^d$ itself. We consider the case where the maximal set $\mathcal M=\{\zeta\}$, some   repelling periodic point, $\zeta$, of period $p$, \ie there exists $\lambda<1$ such that $\|DT_\zeta^{-p}\|<\lambda$, where $DT_\zeta^{-p}$ denotes the inverse of the derivative of $T^p$ at $\zeta$ and $\|\cdot\|$ the usual operator norm induced by the Riemannian metric. 

We further assume that $T^p$ is $C^{1+\eta}$ in a neighbourhood of $\zeta$. In local coordinates around $\zeta$, after identifying a neighbourhood of $\zeta$ with a neighbourhood of the origin in the tangent space, we may write, for some $\eta>0$
\begin{equation}
\label{eq:Taylor}
T^p(x)=\zeta+DT_\zeta^{p}(x-\zeta)+h_1(x-\zeta), \; \text{where $\|h_1(y)\| \leq C_{h_1}\|y\|^{1+\eta}$
as $y\to0$}.
\end{equation}

Now, we focus on the regularity of the measure $\mu$, which we assume to be absolutely continuous with respect to Lebesgue measure, an \emph{ acip}, with H\"older continuous density, $\rho$, so that, for some $\beta>0$, we have
\begin{equation}
\label{eq:density}
\rho(x)=\rho(\zeta)+h_2(x-\zeta),  \quad \text{where $\|h_2(y)\| \leq C_{h_2}\|y\|^{\beta}$,
as $y\to0$,}
\end{equation}
  which implies that 
\begin{equation*}
\left|\mu(B_r(\zeta))-\rho(\zeta)\varsigma r^d\right|\leq 
\tilde \varsigma r^{d+\beta} \quad \text{as $r\to0$}.
\end{equation*}
for some constants $\varsigma>0$ and $\varsigma^*>0$ such that $\tilde \varsigma=\frac{\varsigma^* C_{h2}}{d+\beta}$.

The observable $\Psi\colon \mathcal X\to \R^d$ is assumed to be given by
\begin{equation}
\label{eq:particular-observable}
\Psi(x)=g\left(\|x-\zeta\|\right)\frac{x-\zeta}{\|x-\zeta\|},
\end{equation}
where $g\colon(0,\infty)\to (0,\infty)$ is given by 
\begin{equation}
\label{eq:g-shape}
g(y)=y^{-\frac d{\alpha}}.
\end{equation}

The main ingredient of Theorem~\ref{thm:main} is Condition~\ref{cond:CT}, which we will check using the memory loss properties of the system quantified by the rates of decay of correlations, which are introduced next.
\begin{definition}
\label{def:DC}
Let $\C_1$ and $C_2$ be Banach spaces of real-valued measurable functions on $\mathcal X$.  Define the \emph{correlation} of non-zero functions $\phi\in \C_1$ and $\psi\in \C_2$ with respect to $\mu$ at time $n\in \N$ by
$$\text{Cor}_\mu(\phi, \psi, n): = \frac1{\|\phi\|_{\C_1} \|\psi\|_{\C_2}} \left|\int\phi(\psi\circ T^n)~d\mu- \int \phi~d\mu\int \psi~d\mu\right|.$$
Then we say that the system has \emph{decay of correlations}, with respect to $\mu$, for observables in $\C_1$ \emph{against} observables in $\C_2$ if there exists a rate function $\gamma:\N\to [0, \infty)$ with 
$\lim_{n\to \infty}\gamma(n)=0,$
and for every $\phi\in \C_1$, $\psi\in \C_2$, 
$\text{Cor}_\mu(\phi, \psi, n)\le \gamma(n).$
\end{definition}

We will assume that the systems possess decay of correlations against $L^1(\mu)$, i.e., where $\C_2=L^1(\mu)$.  In this setting we also require a suitable space $\C_1$, a key feature being that the indicator functions on our sets of interest, like the annuli $\A_n(u)$ do not have large norm.  In fact, in the interval setting, for piecewise uniformly expanding maps, we can take $\C_1$ to be the space of functions of bounded variation equipped with the so called $BV$ norm, for example, while in higher-dimensions we can use the quasi-H\"older norm introduced by Saussol \cite{S00}.

\begin{theorem}\label{thm:dyn_app}
Consider a dynamical system $(\mathcal X, \mathcal B_{\mathcal X},\mu,T)$ and an heavy tailed observable $\Psi\colon\mathcal X\to\R^d$ maximised at a repelling periodic point $\zeta$ of period $p$ such that \eqref{eq:Taylor}--\eqref{eq:g-shape} hold and set $\iota=\min\{\beta,\eta\}$. Assume that
$T$ admits exponential decay of correlations against $L^1(\mu)$, with rate function $\gamma$ and that $\|\I_{A_n^{(p)}(u)}\|_{\mathcal C_1}\leq C_{\mathcal C_1}$, for all $n$ and $u$. Then provided $R_n^u$, defined as in \eqref{eq:Rn-def} below, goes to infinity with $n$ , Condition \ref{cond:CT} holds, the extremal index and the tail process exist and the estimate provided by Theorem~\ref{thm:main} applies. Moreover, we have the following formulae for the extremal index, the tail process and for a uniformly continuous function \(f:\tilde\ell_0 \to \R \), with modulus of continuity $w_f$, the error terms are as follows:
\begin{enumerate}
\item the extremal index is $\displaystyle \theta=1-\frac{1}{\det(DT_\zeta^p)}$;

\item the polar decomposition of the anchored tail process is such that $L_Z$ has the usual distribution $(\p(L_Z>v)=v^{-\alpha}$, for all $v>1)$ and 
$$\displaystyle Q_j=\|DT_\zeta^{j}(\Theta)\|^{-d/\alpha}\frac{DT_\zeta^{j}(\Theta)}{\|DT_\zeta^{j}(\Theta)\|}$$
where $\Theta$ is uniformly distributed on $\mathbb S^{d-1}$, for all $j=k p$, for some $k\in\N_0$,  and $Q_j=0$, otherwise;

\item $\displaystyle\Gamma_1^n(\eps)\leq\tilde \varsigma \eps^{-\frac{\alpha(d+\beta)}d}\left(\rho(\zeta)\varsigma \right)^{-\frac{d+\beta}d}n^{-\frac{\beta}d}=\O\left(n^{-\beta/d}\right)$;

\item $\displaystyle\Gamma_2^{q,n}(\eps)\leq q\left(1-\det(DT_\zeta^{-p})\right)\eps^{-\alpha}\frac1{r_n}+\O\left(\frac{n^{-\frac\eta d}}{r_n}+\frac{n^{-\frac\beta d}}{r_n}\right)=
\O\left(\frac{1}{r_n}\right)$

\item $\displaystyle\Upsilon^{q,n}(\eps)=qCC_{h_1}\eps^{-\frac{\alpha\eta}d}\left(\rho(\zeta)\varsigma  \right)^{-\frac{d+\eta}d}n^{-\frac\eta d}+C\tilde \varsigma \eps^{-\frac{\alpha\beta}d}\left(\rho(\zeta)\varsigma \right)^{-\frac{d+\beta}d}n^{-\frac\beta d} =\O\left(n^{-\iota/d}\right)$,
for some constant $C>0$ independent of $\eps, q, n$.

\item $\displaystyle \tilde \Delta_n^{(q)}(\eps)\leq C \eps^{-2\alpha}\frac{\max\{0, r_n-R_n^u\}}{n^2}+CC_{\mathcal C_1}\eps^{-\alpha}\frac1 n\sum_{j=R_n^\eps}^{r_n-1}\gamma(j),$ where $C>0$ is a constant independent of $\eps, q, n$ and 
\begin{equation} 
\label{eq:Rn-def}
R_n^\eps=\inf\left\{j\in\N\colon\;A_n^{(p)}(\eps)\cap T^{-j}\left(\AO_n(\eps)\right)\neq\emptyset\right\};
\end{equation}

\item $\displaystyle \Delta_n^{(q)}(\eps)=(\lfloor q /p\rfloor+1)\tilde \Delta_n^{(q)}(\eps)+C\frac{\eps^{-\alpha}}{n}\lambda^{d\lfloor q /p\rfloor}$;

\item $\displaystyle \Lambda_1^{q,n}(\eps,h_\eps)\leq C\|f\|_\infty q\left[\alpha\chi^{\frac{qd(\alpha+1)}{\alpha}}\tilde\delta_n+ \frac{\tilde\varsigma C_{h2}}{d+\beta}\left(\varsigma\rho(\zeta)\right)^{-\frac{d+\beta}d}\eps^{-\alpha\frac{\beta}d}n^{-\frac{\beta}d}\right]+w_f\left(\tilde \delta_n\right)$, where $C>0$ is a constant independent of $\eps,q,n$ and $\tilde \delta_n$ is given by \eqref{eq:tilde-delta} and is such that $\tilde \delta_n=\O\left(n^{-\frac\eta d}\right)$.

\item $\displaystyle \Lambda_2^{q}(\eps,h_\eps)\leq w_f\left(\lambda^{\left\lfloor \frac q p\right\rfloor}\right)$.

\end{enumerate}
\end{theorem}

\begin{remark}
\label{rem:rn-sequence}
In many settings, including all the applications in this paper, we can use the Hartman--Grobman theorem, which says that we can locally linearise $T^p$ around $\zeta$ which implies that there is some $C>0$ depending on $DT^p(\zeta)$ such that for any large $u$, $R_n^u\ge C\log n$.

We also note that natural choices of $r_n$ include $r_n=n^b$ for $b\in (0, 1)$.
\end{remark}

\begin{remark}
While our assumption requires exponential decay of correlations against $L^1(\mu)$, in fact, during the proof one realises that summable decay of correlations is enough. However, we recall that summable decay of correlations against $L^1(\mu)$ implies exponential decay of correlations for H\"older observables against $L^\infty$, as proved in \cite[Theorem~B]{AFLV11}, which means that our assumption is not necessarily too strong. In all applications considered here and in the previous literature, summable decay of correlations against $L^1$ occurs in fact at an exponential rate.
\label{rmk:AFLV}
\end{remark}

\begin{proof}
Let $(a_n)_{n\in\N}$ be such that 
$$
g^{-1}(a_n)=\left(\frac{1}{\rho(\zeta)\varsigma n}\right)^{\frac1d}\iff a_n=\left(\rho(\zeta)\varsigma  n\right)^{\frac1\alpha}.
$$
Note that for this choice of $(a_n)_{n\in\N}$, we have
\begin{equation}
\label{eq:g-1uan}
g^{-1}(ua_n)=u^{-\frac{\alpha}d}\left(\rho(\zeta)\varsigma  n\right)^{-\frac1d}.
\end{equation}
Observing that $\AO_n(u))=\left\{\|X_0\|>u a_n\right\}=\{x\colon g(\|x-\zeta\|)>u a_n\}=B_{g^{-1}(ua_n)(\zeta)}$, it follows by \eqref{eq:density} that $\left|\mu(\AO_n(u))-\rho(\zeta)\varsigma\left(g^{-1}(ua_n)\right)^d\right|\leq\tilde \varsigma\left(g^{-1}(ua_n)\right)^{d+\beta}$ and then
\begin{align}
\left|\mu(\AO_n(u))-\frac{u^{-\alpha}}{n}\right|&\leq \tilde \varsigma u^{-\frac{\alpha(d+\beta)}d}\left(\rho(\zeta)\varsigma  n\right)^{-\frac{d+\beta}d}
\label{eq:mu-AO}
\end{align}
It follows that 
$$
\Gamma_1^n(\eps)=\left|n\mu\left(\AO_n(\eps)\right)-\eps^{-\alpha}\right|\leq\tilde \varsigma \eps^{-\frac{\alpha(d+\beta)}d}\left(\rho(\zeta)\varsigma \right)^{-\frac{d+\beta}d}n^{-\frac{\beta}d}=\O\left(n^{-\frac{\beta}{d}}\right)
$$
Observe that if $\|x-\zeta\|<g^{-1}(ua_n)$ then $\|h_1(x-\zeta)\|\leq C_{h_1}\left(g^{-1}(ua_n)\right)^{1+\eta}=\O\left(n^{-\frac{1+\eta}{d}}\right)$. Note also that since $\zeta$ is a repelling periodic point, then for $q\geq p$ and $n$ sufficiently large we have 
$$
\A_n(u)=\AO_n(u)\setminus T^{-p}\left(\AO_n(u)\right).
$$
Hence, using \eqref{eq:Taylor}, we have
$$
\delta_n\colon=\dist_H\left(\A_n(u),\AO_n(u)\setminus DT_\zeta^{-p}\left(\AO_n(u)\right)\right)\leq C_{h_1}\left(g^{-1}(ua_n)\right)^{1+\eta}=\O\left(n^{-\frac{1+\eta}{d}}\right),
$$
where $\dist_H$ is the Hausdorff distance. Noting that $\A_n(u)\triangle \left(\AO_n(u)\setminus DT_\zeta^{-p}\left(\AO_n(u)\right)\right)$ is contained in an ring shaped set of width $\delta_n$ around the ($d-1$)-dimensional, ellipsoid shaped  set $DT_\zeta^{-p}\left(\AO_n(u)\right)$ whose semi-axis have lengths of order $g^{-1}(ua_n)=\O(n^{-1/d})$. It follows that there exists a constant $C>0$ such that 
\begin{align}
\label{eq:diff-leb}
\leb\Bigg(\A_n(u)\triangle& \left(\AO_n(u)\setminus DT_\zeta^{-p}\left(\AO_n(u)\right)\right)\Bigg)\leq C \delta_n\left(g^{-1}(ua_n)\right)^{d-1}\\
&\leq CC_{h_1}\left(g^{-1}(ua_n)\right)^{d+\eta}= CC_{h_1}u^{-\frac{\alpha(d+\eta)}d}\left(\rho(\zeta)\varsigma  n\right)^{-\frac{d+\eta}d} =\O\left(n^{-\frac{d+\eta}{d}}\right)\nonumber
\end{align}
Using \eqref{eq:density}, we have
\begin{align*}
\Bigg|\mu\left(\AO_n(u)\setminus DT_\zeta^{-p}\left(\AO_n(u)\right)\right)&-\rho(\zeta)\left(1-\frac{1}{\det(DT_\zeta^p)}\right)\leb\left(\AO_n(u)\right)\Bigg|&\leq \tilde \varsigma \left(g^{-1}(ua_n)\right)^{d+\beta} \\
&\leq \tilde \varsigma u^{-\frac{\alpha(d+\beta)}d}\left(\rho(\zeta)\varsigma  n\right)^{-\frac{d+\beta}d} =\O\left(n^{-\frac{d+\beta}{d}}\right),
\end{align*}
which together with \eqref{eq:diff-leb} implies
\begin{align}
\left|\mu\left(\A_n(u)\right)-\left(1-\det(DT_\zeta^{-p})\right)u^{-\alpha}n^{-1}\right|&\leq+ CC_{h_1}u^{-\frac{\alpha(d+\eta)}d}\left(\rho(\zeta)\varsigma  n\right)^{-\frac{d+\eta}d} \nonumber \\
&\quad 
+\tilde \varsigma u^{-\frac{\alpha(d+\beta)}d}\left(\rho(\zeta)\varsigma  n\right)^{-\frac{d+\beta}d}  =\O\left(n^{-\frac{d+\iota}{d}}\right)
\label{eq:muA_nq}
\end{align}
We are now able to settle the estimate
\begin{align*}
\Gamma_2^{q,n}(\eps)&=q\frac{n}{r_n}\mu\left(\A_n(u)\right)\leq q\left(1-\det(DT_\zeta^{-p})\right)\eps^{-\alpha}\frac1{r_n}+ qCC_{h_1}\eps^{-\frac{\alpha(d+\eta)}d}\left(\rho(\zeta)\varsigma  \right)^{-\frac{d+\eta}d}\frac{n^{-\frac\eta d}}{r_n}\\
&\quad +\tilde \varsigma \eps^{-\frac{\alpha(d+\beta)}d}\left(\rho(\zeta)\varsigma \right)^{-\frac{d+\beta}d}\frac{n^{-\frac\beta d}}{r_n} =\O\left(\frac{1}{r_n}\right).
\end{align*}
Putting together \eqref{eq:mu-AO} and \eqref{eq:muA_nq}, we get
$$
\theta_{q,n}=\frac{\mu\left(\A_n(u)\right)}{\mu\left(\AO_n(u)\right)}=\left(1-\det(DT_\zeta^{-p})\right)+\O\left(n^{-\frac{\iota}{d}}\right).
$$
The formula for the Extremal Index is now clear and, moreover, there exists a constant $C>0$ such that
$$
\Upsilon^{q,n}(\eps)\leq qCC_{h_1}\eps^{-\frac{\alpha\eta}d}\left(\rho(\zeta)\varsigma  \right)^{-\frac{d+\eta}d}n^{-\frac\eta d}+C\tilde \varsigma \eps^{-\frac{\alpha\beta}d}\left(\rho(\zeta)\varsigma \right)^{-\frac{d+\beta}d}n^{-\frac\beta d} =\O\left(n^{-\iota/d}\right).
$$
We focus now on the validity of Condition \ref{cond:CT} and on the estimation of $\Delta^{(q)}_n(u)$ and $\tilde\Delta^{(q)}_n(u)$. Since $\zeta$ is a repelling periodic point of period $p$, then it is clear that for all fixed $j$ such that $j\neq0\mod p$ and for $n$ sufficiently large, $\AO_n(u)\cap T^{-j}\left(\AO_n(u)\right)=\emptyset$.

For $q\geq p$, we can decompose the set $\AO_n(u)\cap \mathscr W^c_{q+1,r_n}\left(\AO_n(u)\right)$ on the number of cluster observations before reaching time $q$:
\begin{align}
\label{eq:Delta-n-estimate}
\Delta^{(q)}_n(u)&=\sum_{i=0}^{\lfloor q/p\rfloor-1}\mu\left(\bigcap_{j=0}^{i-1}T^{-jp}\left(\AO_n(u)\right)\cap T^{-ip}\left(A_n^{(p)}(u)\right)\cap \mathscr W^c_{q+1,r_n}\left(\AO_n(u)\right)\right)+\nonumber\\
&\quad + \mu\left(\bigcap_{j=0}^{\lfloor q/p\rfloor}T^{-jp}\left(\AO_n(u)\right)\cap \mathscr W^c_{q+1,r_n}\left(\AO_n(u)\right)\right)=\colon\sum_{i=0}^{\lfloor q/p\rfloor-1}\mathcal D_i+\mathcal H
\end{align}
By stationarity, for all $i=0,\ldots\lfloor q/p\rfloor-1$, we have
$$
\mathcal D_i\leq  \mu\left(A_n^{(p)}(u)\cap \mathscr W^c_{q+1-ip,r_n-ip}\left(\AO_n(u)\right)\right)\leq \tilde \Delta_n^{(p)}(u)
$$
Using the assumption on decay of correlations against $L^1$, with $\phi=\I_{A_n^{(p)}(u)}$ and $\psi=\I_{\AO_n(u)}$, we have
\begin{align*}
\tilde \Delta_n^{(p)}(u)&\leq \sum_{j=R_n^u}^{r_n-1}\mu\left(A_n^{(p)}(u)\cap T^{-j}\left(\AO_n(u)\right)\right)\leq \sum_{j=R_n^u}^{r_n-1}\left[\mu\left(A_n^{(p)}(u)\right)\mu\left(\AO_n(u)\right)+C_{\mathcal C_1}\mu\left(\AO_n(u)\right)\gamma(j)\right]\\
&\leq (r_n-R_n^u)\left(\mu\left(\AO_n(u)\right)\right)^2+C_{\mathcal C_1}\mu\left(\AO_n(u)\right)\sum_{j=R_n^u}^{r_n-1}\gamma(j).
\end{align*}

Note that in the case $R_n^u\ge r_n$ then the above terms are all zero.  In any case, since $R_n^u\xrightarrow[n\to\infty]{}\infty$, we obtain $\lim_{n\to\infty}n\tilde \Delta_n^{(p)}(u)=0$.

Again, using that $\zeta$ is a repelling periodic point and that $\|DT^{-p}_\zeta\|\leq \lambda<1$, then by \eqref{eq:density}--\eqref{eq:g-shape} there exists a constant $C$ such that
$$
\mathcal H\leq C \lambda^{\lfloor q/p\rfloor}\mu\left(\AO_n(u)\right).
$$
Now, observe that 
$$
\lim_{n\to\infty}n\sum_{i=0}^{\lfloor q/p\rfloor-1}\mathcal D_i \leq \lim_{n\to\infty}\lfloor q/p\rfloor n \tilde \Delta_n^{(p)}(u)=0
$$
and
$$
\limsup_{n\to\infty}n\mathcal H\leq \limsup_{n\to\infty} C \lambda^{d\lfloor q/p\rfloor}n\mu\left(\AO_n(u)\right)= C \lambda^{d\lfloor q/p\rfloor} u^{-\alpha}\xrightarrow[q\to\infty]{}0.
$$
Hence, $\lim_{q\to\infty}\limsup_{n\to\infty}\Delta^{(q)}_n(u)=0$ and Condition \ref{cond:CT} holds.

Now, we compute the anchored tail process and estimate $\Lambda_1^{q,n}$ and $\Lambda_2^q$. We start by defining a function from $\mathcal X$ to the tangent space of $\mathcal X$ at $\zeta$, which, here, for simplicity we do not distinguish and identify both as $\R^d$, namely, we set $\omega_0\colon \R^d\to\R^d$ to be given by
$$
\omega_0(x):=x-\zeta
$$
and by taking the composition with $T^{r_n}$ we also define:
$$
\omega=\omega(x):=\omega_0\circ T^{r_n}(x)\quad\omega^*=\omega^*(x):=\frac{\omega(x)}{\|\omega(x)\|}\quad\text{and}\quad
v=v(x):=\frac{\|\omega(x)\|}{g^{-1}(ua_n)}. 
$$
Recall that to compute the tail process we need to condition on the event 
$$
\{\|\X_{r_n}\|>ua_n\}=\left\{x\colon T^{r_n}(x)\in B_{g^{-1}(ua_n)}(\zeta)\right\},
$$
which is to say that conditioned on this event, we must have that $\|\omega\|<g^{-1}(ua_n)$, $\omega^*\in\mathbb S^{d-1}$ and $v\in[0,1)$.

Recall that, in order to obtain the tail process we need to compute the distribution of 
$$
\frac{\X_{r_n+kp+\ell}}{ua_n}=\frac{g\left(\left\|T^{r_n+kp+\ell}(x)-\zeta\right\|\right)}{ua_n}\frac{T^{r_n+kp+\ell}(x)-\zeta}{\left\|T^{r_n+kp+\ell}(x)-\zeta\right\|},
$$
conditioned on the fact that $\{\|\X_{r_n}\|>ua_n\}$. We will see that for $k\geq -s$ and $\ell=0$, we have
\begin{equation}
\label{eq:tail-process-main-estimate}
\left\|\frac{\X_{r_n+kp}}{ua_n}-v^{-\frac{d}{\alpha}}\left\|DT_\zeta^{kp}(\omega^*)\right\|^{-\frac{d}{\alpha}}\frac{DT_\zeta^{kp}(\omega^*)}{\left\|DT_\zeta^{kp}(\omega^*)\right\|}\right\|=\O\left(n^{-\frac{\eta}{d}}\right),
\end{equation}
while for $\ell\neq 0$ or $k<-s$, we have 
\begin{equation}
\label{eq:tail-process-estimate-0}
\left\|\frac{\X_{r_n+kp+\ell}}{ua_n}\right\|=\O\left(n^{-\frac{1}{\alpha}}\right).
\end{equation}
Using the linearisation domain around the repelling periodic point $\zeta$, provided by the Hartman--Grobman theorem, the entrance of the orbit of $x$ into $B_{g^{-1}(ua_n)}(\zeta)$ can only be preceded by a finite number $s\in\mathbb{N}_0$ of previous entrances into $B_{g^{-1}(ua_n)}(\zeta)$ occurring at iterates that are multiples of $p$. Hence, for every integer $k\geq -s$ and every $\ell=0,\ldots,p-1$, we have
\begin{equation}
\label{eq:taylor-approximation}
T^{r_n+kp+\ell}(x)=T^\ell(\zeta)+DT_\zeta^{kp+\ell}(\omega)+h_1^{kp+\ell}(\omega), 
\end{equation}
where $$\|h_1^{kp+\ell}(\omega)\|\leq k\chi^{(kp+\ell)(1+\eta)}C_{h_1}\|\omega\|^{1+\eta}+\O(\|\omega\|^{1+2^\eta}),$$ for $\chi=\|DT_\zeta\|_{\infty}$.

We start by considering the case where $k\geq -s$ and $\ell=0$ and estimate first 
$$\left\|\frac{\X_{r_n+kp+\ell}}{ua_n}\right\|=\frac{g\left(\left\|T^{r_n+kp+\ell}(x)-\zeta\right\|\right)}{ua_n}.$$
 Recalling \eqref{eq:g-shape} the facts that $\|\omega\|=g^{-1}(ua_n)v$, $a_n=(\rho(\zeta)\varsigma n)^{1/\alpha}$ and using \eqref{eq:taylor-approximation} we obtain
\begin{align*}
E_1:&=\left|\frac{g\left(\left\|T^{r_n+kp}(x)-\zeta\right\|\right)}{ua_n}-v^{-\frac{d}{\alpha}}\left\|DT_\zeta^{kp}(\omega^*)\right\|^{-\frac{d}{\alpha}}\right|\\&
\leq k\chi^{kp(1+\eta)}\lambda^{k\left(\frac d\alpha+1\right)}C_{h_1}\frac{d}{\alpha}(\rho(\zeta)\varsigma)^{-\frac{\eta}{d}}u^{-\frac{\alpha\eta}{d}}v^{-\frac{d}{\alpha}+\eta}n^{-\frac{\eta}{d}}+\O\left(n^{-\frac{2\eta}{d}}\right)
\end{align*}
The same type of argument leads to
\begin{align*}
E_2:&=\left\|\frac{T^{r_n+kp}(x)-\zeta}{\left\|T^{r_n+kp}(x)-\zeta\right\|}-\frac{DT_\zeta^{kp}(\omega^*)}{\left\|DT_\zeta^{kp}(\omega^*)\right\|}\right\| \\&
\leq \left\|T^{r_n+kp}(x)-\zeta\right\|\left|\frac{1}{ \left\|T^{r_n+kp}(x)-\zeta\right\|}-\frac{1}{\left\|DT_\zeta^{kp}(\omega)\right\|} \right|+\left\|\frac{T^{r_n+kp}(x)-\zeta}{\left\|DT_\zeta^{kp}(\omega)\right\|}-\frac{DT_\zeta^{kp}(\omega)}{\left\|DT_\zeta^{kp}(\omega)\right\|}\right\|\\
&\leq 2k\lambda ^k\chi^{kp(2+\eta)}C_{h_1}\|\omega\|^\eta+\O\left(\|\omega\|^{2\eta}\right)\\
&= 2k\lambda ^k\chi^{kp(2+\eta)}C_{h_1}(\rho(\zeta)\varsigma)^{-\eta/d} u^{-\alpha\eta/d}v^\eta n^{-\eta/d}+\O\left(n^{-2\eta/d}\right)
\end{align*}
Joining everything we finally establish \eqref{eq:tail-process-main-estimate}:
\begin{align*}
\Bigg\|\frac{\X_{r_n+kp}}{ua_n}-&v^{-\frac{d}{\alpha}}\left\|DT_\zeta^{kp}(\omega^*)\right\|^{-\frac{d}{\alpha}}\frac{DT_\zeta^{kp}(\omega^*)}{\left\|DT_\zeta^{kp}(\omega^*)\right\|}\Bigg\|\leq E_1+v^{-\frac{d}{\alpha}}\left\|DT_\zeta^{kp}(\omega^*)\right\|^{-\frac{d}{\alpha}} E_2\\
&\leq \left(2+\frac{d}{\alpha}\right)k\lambda^{k\left(\frac d\alpha+1\right)}\chi^{kp(2+\eta)}C_{h_1}(\rho(\zeta)\varsigma)^{-\frac{\eta}{d}}u^{-\frac{\alpha\eta}{d}}v^{-\frac{d}{\alpha}+\eta}n^{-\frac{\eta}{d}}+\O\left(n^{-\frac{2\eta}{d}}\right)=:\tilde \delta_{n,k}
\end{align*}
Let us define for future use: 
\begin{equation}
\label{eq:tilde-delta}
\tilde \delta_n:=\max\left\{\tilde \delta_{n,k}\colon k\leq \left\lfloor \frac q p \right\rfloor\right\}.
\end{equation}
Now, we turn to \eqref{eq:tail-process-estimate-0}. We consider first the case $k\geq-s$ and $\ell\neq0$. Since $\zeta$ is a periodic point of prime period $p$, then $\mathbf m=\min\{\|T^\ell(\zeta)-\zeta\|\colon \ell=1,\ldots, p-1\}>0$. Again, recalling that $\|\omega\|=g^{-1}(ua_n)v=\O\left(n^{-\frac1d}\right)$, $a_n=(\rho(\zeta)\varsigma n)^{1/\alpha}$ and using \eqref{eq:taylor-approximation}, we obtain 
\begin{align*}
\left\|\frac{\X_{r_n+kp+\ell}}{ua_n}\right\|&=\frac{g\left(\left\|T^{r_n+kp+\ell}(x)-\zeta\right\|\right)}{ua_n}\leq \frac{g\left(\mathbf m-\left\|DT_\zeta^{kp+\ell}(\omega)+h_1^{kp+\ell}(\omega)\right\|\right)}{ua_n}\\
&\leq \frac{\mathbf m^{-\frac{d}{\alpha}}}{u(\rho(\zeta)\varsigma n)^{\frac1{\alpha}}}+\O\left(n^{-\frac{1}{\alpha}-\frac{1}{d}}\right)=\frac{\mathbf m^{-\frac{d}{\alpha}}}{u(\rho(\zeta)\varsigma)^{\frac1{\alpha}}}n^{-\frac1{\alpha}}+\O\left(n^{-\frac{1}{\alpha}-\frac{1}{d}}\right)
\end{align*}
Assuming that $q>(s+1)p$, we consider now the case $k<-s$. Recall that $s$ is such that $T^{r_n-(s+1)p}(x)$ does not belong to $B_{g^{-1}(ua_n)}(\zeta)$, while $T^{r_n-sp}(x)$ does, which means that the first must belong to a neighbourhood of some point $y\in T^{-p}(\zeta)\setminus\{\zeta\}$. We claim that for $j=1,\ldots,q-(s+1)p$, we must have that $T^{r_n-(s+1)p-j}(x)$ belongs to some neighbourhood of $z_j\in T^{-j}(y)$ and that $z_j\neq \zeta$, for all such $j$. Assume this is not true and write $j=ip+\ell$, for some $i\in\N_0$ and $\ell=0,\ldots,p-1$. If $\ell\neq0$ then since $T^j(z)=y$, we must have $T^{(i+1)p+\ell}(z)=T^p(y)=\zeta$ and since $z=\zeta$ and $\zeta$ is a periodic point of prime period $p$, then $T^{(i+1)p+\ell}(z)=T^\ell(\zeta)$, which gives a contradiction since clearly $T^\ell(\zeta)\neq \zeta$. Now, if $\ell=0$ and $z=\zeta$, then on one hand we should have $T^{ip}(z)=\zeta$ and, on the other hand, $T^{ip}(z)=y$, which gives a contradiction since $y\neq\zeta$. Hence, the claim is true and therefore $\tilde{\mathbf m}=\min\{\|z_j-\zeta\|\colon j=1,\ldots, q-(s+1)p\}>0$. Now, the same argument leads again to 
\begin{align*}
\left\|\frac{\X_{r_n+kp+\ell}}{ua_n}\right\|&=\frac{\tilde{\mathbf m}^{-\frac{d}{\alpha}}}{u(\rho(\zeta)\varsigma)^{\frac1{\alpha}}}n^{-\frac1{\alpha}}+\O\left(n^{-\frac{1}{\alpha}-\frac{1}{d}}\right),
\end{align*}
for $k<-s$, which means that \eqref{eq:tail-process-estimate-0} holds, as well.

Assuming that $T^{r_n}(x)\in B_{g^{-1}(ua_n)}(\zeta)$, we define the process $(\tilde Y_j)_{j=-q,\ldots,q}$ by:  
\begin{equation}
\label{eq:tildeY}
\tilde Y_{j}(x)=v(x)^{-\frac{d}{\alpha}}\left\|DT_\zeta^{j}(\omega^*(x))\right\|^{-\frac{d}{\alpha}}\frac{DT_\zeta^{j}(\omega^*(x))}{\left\|DT_\zeta^{j}(\omega^*(x))\right\|}, \;\text{if $j=kp$, for some $k\geq -s$} 
\end{equation}
and $\tilde Y_{j}(x)=0$, otherwise, where $s$ is as described above.

Note that \eqref{eq:tail-process-main-estimate} and
\eqref{eq:tail-process-estimate-0} imply that
\[
\left\|\frac{\X_j}{u a_n}-\tilde Y_j\right\|
=
\begin{cases}
\O\left(n^{-\eta/d}\right), & \text{if } j = kp \text{ for some } k \geq -s, \\[0.8ex]
\O\left(n^{-1/\alpha}\right), & \text{otherwise.}
\end{cases}
\]
Now observe that choosing $x$ according to the stationary measure $\mu$ conditioned on the event $T^{r_n}(x)\in B_{g^{-1}(ua_n)}(\zeta)$ is the same as saying that $T^{r_n}(x)$ is chosen inside $B_{g^{-1}(ua_n)}(\zeta)$ according to the conditional measure $\mu$ on the referred ball. If we assume for the sake of simplicity that $\mu$ is Lebesgue measure then $T^{r_n}(x)$ is uniformly distributed on $B_{g^{-1}(ua_n)}(\zeta)$, which means that $(v(x))^d$ is uniformly distributed on $[0,1]$ and $\omega^*(x)$ is uniformly distributed on $\mathbb S^{d-1}$. 
Since as $n\to\infty$, we have that the radius $g^{-1}(ua_n)\to0$ and recalling \eqref{eq:density} then $\mu$ behaves indeed asymptotically as Lebesgue measure and therefore it is clear that the tail process $(Y_j)_j$ can be written as
 \[
Y_j
=
\begin{cases}
V^{-\frac{d}{\alpha}}\left\|DT_\zeta^{j}(\Theta)\right\|^{-\frac{d}{\alpha}}\frac{DT_\zeta^{j}(\Theta)}{\left\|DT_\zeta^{j}(\Theta)\right\|}, 
& \text{if } j = kp \text{ for some } k \geq -S, \\[0.8ex]
0,& \text{otherwise.}
\end{cases}
\]
where $V=U^{\frac{1}{d}}$, with $U$ uniformly distributed on $[0,1]$, $\Theta$ is uniformly distributed on $\mathbb S^{d-1}$ and $S$ is bounded by a geometric distribution. 

Note that to obtain the anchored tail process $(Z_j)_j$, one only needs to observe that this corresponds to saying that the extreme observation at time $0$ initiated the cluster and therefore $S=0$.

Now, we estimate 
$$
\Lambda_1^{q,n}(\eps,h_\eps)=\left|\E\left(\bar h_\eps^q(\mathbb X_n^{r_n-q,r_n+q+1}/\eps)\;\middle\vert\;\|\X_{r_n}\|>\eps a_n\right)- \E(\bar h_\eps^q(Y_{-q},\ldots,Y_{q}))\right|,
$$
where $h_\eps(\tilde\x)=f_\eps(\tilde \x)\I_{\sup_{j\leq-1}\|x_j\|\leq 1}$ and $\bar h_\eps$ as in \eqref{eq:f-bar-q}. Recall that the latter is defined on $\R^{2q+1}$.

Let $D_j=\{  \mathbb x \in \R^{2q+1}\colon \|x_j\|=\eps\;\text{or}\; \|x_j\|=\eps\}$ and let $\mathbf D=\bigcup_{j=-q}^q D_j$. Observe that if $\mathbb y$ is such that $\|\mathbb x -\mathbb y\|<\dist\left(\mathbb x, \mathbf D\right)$, then 
\begin{equation}
\label{eq:modulus-of-continuity}
\left|h_\eps(\mathbb x)-h_\eps(\mathbb y)\right|\leq w_f\left(\|\mathbb x -\mathbb y\|\right).
\end{equation}

We define for $j=kp$:
\begin{align*}
L_j^{\tilde \delta_n}&=\left\{\eps-\tilde \delta_n\leq\| Y_j\|\leq\eps+\tilde \delta_n\;\text{or}\;1-\tilde \delta_n\leq\| Y_j\|\leq1+\tilde \delta_n\right\},
\\
\tilde L_j^{\tilde \delta_n}&=\left\{x\colon \eps-\tilde \delta_n\leq\|\tilde Y_j(x)\|\leq\eps+\tilde \delta_n\;\text{or}\;1-\tilde \delta_n\leq\|\tilde Y_j(x)\|\leq1+\tilde \delta_n\right\} 
\end{align*}
and $\tilde{\mathcal L}_n=\bigcup_{j=-q}^q\tilde L_j^{\tilde \delta_n}$, $\mathcal L_n=\bigcup_{j=-q}^q L_j^{\tilde \delta_n}$. 
We start by breaking $\Lambda_1^{q,n}(\eps,f)$ into three pieces:
\begin{align*}
\Lambda_1^{q,n}&(\eps,h_\eps)\leq \left|\E\left(\bar h_\eps^q\cdot\I_{\tilde{\mathcal L}_n}(\mathbb X_n^{r_n-q,r_n+q+1}/\eps )\;\middle\vert\;\|\X_{r_n}\|>\eps  a_n\right)- \E(\bar h_\eps^q\cdot\I_{{\mathcal L}_n}(Y_{-q},\ldots,Y_{q}))\right|\\
&+\E\left(\left|\bar h_\eps^q\cdot\I_{\tilde{\mathcal L}_n^c}(\mathbb X_n^{r_n-q,r_n+q+1}/\eps )-\bar h_\eps^q\cdot\I_{\tilde{\mathcal L}_n^c}(\tilde Y_{-q},\ldots,\tilde Y_{q})\right|\;\middle\vert\;\|\X_{r_n}\|>\eps  a_n\right)\\
&+\left|\E\left(\bar h_\eps^q\cdot\I_{\tilde{\mathcal L}_n^c}(\tilde Y_{-q},\ldots,\tilde Y_{q})\;\middle\vert\;\|\X_{r_n}\|>\eps  a_n\right)-\E(\bar h_\eps^q\cdot\I_{{\mathcal L}_n^c}(Y_{-q},\ldots,Y_{q}))\right|=:I_n+I\!\!I_n+I\!\!I\!\!I_n.
\end{align*}
We focus first on the first term, for which we use Corollary~\ref{cor:spectral-independence}:
\begin{align*}
I_n&\leq \frac{\|f\|_\infty \int \I_{\tilde{\mathcal L}_n}\I_{\|\X_{r_n}\|>\eps a_n} \,\mathrm d\mu}{\mu\left(\|\X_{r_n}\|>\eps a_n\right)}+\|f\|_\infty\E(\I_{{\mathcal L}_n}(Y_{-q},\ldots,Y_{q}))\\
&\leq\|f\|_\infty\sum_{j=-q}^q\left[{\textstyle\frac{\mu\left(\tilde L_j^{\tilde \delta_n}\cap T^{-r_n}\left( B_{g^{-1}(\eps a_n)}(\zeta)\right)\right)}{\mu\left(B_{g^{-1}(\eps a_n)}(\zeta)\right)}}+\int_{\eps /\|Q_j\|-\tilde \delta_n}^{\eps /\|Q_j\|+\tilde \delta_n}\alpha y^{-\alpha-1}\mathrm d y+\int_{1/\|Q_j\|-\tilde \delta_n}^{1/\|Q_j\|+\tilde \delta_n}\alpha y^{-\alpha-1}\mathrm d y\right]\\
&\leq\|f\|_\infty(2q+1)\left[{\textstyle\frac{\mu\left(\tilde L_j^{\tilde \delta_n}\cap T^{-r_n}\left( B_{g^{-1}(\eps a_n)}(\zeta)\right)\right)}{\eps^{-\alpha} n^{-1}}}+\alpha\chi^{\frac{qd(\alpha+1)}{\alpha}}\tilde\delta_n\right](1+\oo(1)),
\end{align*}
since $\max_{j=-q,\ldots,q}\|Q_j\|^{\alpha+1}\leq \chi^{\frac{qd(\alpha+1)}{\alpha}}$. 

We are left to estimate $E_1:=\mu\left(\tilde L_j^{\tilde \delta_n}\cap T^{-r_n}\left( B_{g^{-1}(\eps a_n)}(\zeta)\right)\right)$, which we do next. In order to ease the notation, we let $A=DT_\zeta^p$. We define:
$$L_{j,0}^{\tilde \delta_n}=\left\{x\colon \eps-\tilde \delta_n\leq\left[\frac{\|A^k(\omega_0(x))\|}{g^{-1}(\eps a_n)}\right]^{-\frac d\alpha}\leq\eps+\tilde \delta_n\;\text{or}\;1-\tilde \delta_n\leq\left[\frac{\|A^k(\omega_0(x))\|}{g^{-1}(\eps a_n)}\right]^{-\frac d\alpha}\leq1+\tilde \delta_n\right\}.$$ 
Note that $L_j^{\tilde \delta_n}=T^{-r_n}(L_{j,0}^{\tilde \delta_n})$, hence by stationarity we have $E_1=\mu\left(L_{j,0}^{\tilde \delta_n}\cap B_{g^{-1}(\eps a_n)}(\zeta)\right)$. Using \eqref{eq:density}, we may now replace $\mu$ by Lebesgue measure to write
\begin{align*}
E_1&\leq \rho(\zeta)\leb\left(L_{j,0}^{\tilde \delta_n}\cap B_{g^{-1}(\eps a_n)}\right)+\int_{B_{g^{-1}(\eps a_n)}(\zeta)}\left\|h_2(\omega_0(x))\right\|\,\mathrm d\leb
=:\rho(\zeta)E_2+E_3
\end{align*}
Now
observe that $L_{j,0}^{\tilde \delta_n}$ corresponds to the image by the linear map $A^{-k}$ of two ring shaped regions around the radii 
$g^{-1}(\eps a_n)\eps^{-\frac{\alpha}{d}}$ and $g^{-1}(\eps a_n)$ of widths $\frac\alpha d\eps^{-\frac{\alpha} {d}-1}g^{-1}(\eps a_n)\tilde\delta^n(1+\oo(1))$ and $\frac\alpha dg^{-1}(\eps a_n)\tilde\delta^n(1+\oo(1))$, respectively.
 
Since $\max_{k=-\lfloor q/p\rfloor,\ldots,\lfloor q/p\rfloor}\det\left(A^{-k}\right)\leq \chi^{qd}$ and $\eps<1$, then
$$
E_2\leq 4\alpha\varsigma \chi^{qd}\left(g^{-1}(\eps a_n)\right)^{d}\tilde\delta^n(1+\oo(1))=4\alpha \left(\rho(\zeta)\right)^{-1} \chi^{qd}\eps ^{-\alpha}n^{-1}\tilde\delta^n(1+\oo(1)). 
$$
We also have
\begin{align*}
E_3&\leq C_{h_2}\int_{B_{g^{-1}(\eps a_n)}(\zeta)}\left\|\omega_0(x)\right\|^\beta\,\mathrm d\leb\leq \frac{\tilde\varsigma C_{h2}}{d+\beta}\left(g^{-1}(\eps a_n)\right)^{d+\beta}\\ 
&\leq \frac{\tilde\varsigma C_{h2}}{d+\beta}\left(\varsigma\rho(\zeta)\right)^{-\frac{d+\beta}d}\eps ^{-\alpha\frac{d+\beta}d}n^{-\frac{d+\beta}d}
\end{align*}
which implies
$$E_1\leq 4\alpha  \chi^{qd}\eps ^{-\alpha}n^{-1}\tilde\delta^n(1+\oo(1))+ \frac{\tilde\varsigma C_{h2}}{d+\beta}\left(\varsigma\rho(\zeta)\right)^{-\frac{d+\beta}d}\eps ^{-\alpha\frac{d+\beta}d}n^{-\frac{d+\beta}d}.$$ 
We are finally left with the estimate:
\begin{align*}
I_n&\leq\|f\|_\infty(2q+1)\left[4\alpha  \chi^{qd}\tilde\delta^n+ \frac{\tilde\varsigma C_{h2}}{d+\beta}\left(\varsigma\rho(\zeta)\right)^{-\frac{d+\beta}d}\eps ^{-\alpha\frac{\beta}d}n^{-\frac{\beta}d}+\alpha\chi^{\frac{qd(\alpha+1)}{\alpha}}\tilde\delta_n\right](1+\oo(1))\\
&\leq \|f\|_\infty(2q+1)\left[5\alpha\chi^{\frac{qd(\alpha+1)}{\alpha}}\tilde\delta_n+ \frac{\tilde\varsigma C_{h2}}{d+\beta}\left(\varsigma\rho(\zeta)\right)^{-\frac{d+\beta}d}\eps ^{-\alpha\frac{\beta}d}n^{-\frac{\beta}d}\right](1+\oo(1)).
\end{align*}
Note that $I_n=\O\left(n^{-\frac \iota d}\right).$

Regarding the term $I\!\!I_n$, we notice that, on $\tilde{\mathcal L}_n^c$, by definition, we can use \eqref{eq:modulus-of-continuity} and obtain
$$
I\!\!I_n\leq w_f\left(\tilde \delta_n\right).
$$

For the term $I\!\!I\!\!I_n$ observe that we only need to estimate the error produced by replacing the measure $\mu$ by $\leb$ in the first integral, which can be estimated just as we did with term $E_3$ above, giving:
$$
I\!\!I\!\!I_n\leq \frac{\|f\|_\infty\tilde\varsigma C_{h2}}{d+\beta}\frac{\left(g^{-1}(\eps a_n)\right)^{d+\beta}}{\eps ^{-\alpha} n^{-1}}(1+\oo(1))\leq \frac{\|f\|_\infty\tilde\varsigma C_{h2}}{d+\beta}\left(\varsigma\rho(\zeta)\right)^{-\frac{\beta}d}\eps ^{-\alpha\frac{\beta}d}n^{-\frac{d+\beta}d}(1+\oo(1)),
$$
which means that $I\!\!I\!\!I_n=\oo(I_n)$.

Finally, observing that $d'\left(\tilde\pi(Y_{-q},\ldots,Y_{q}),\tilde\pi((Y_j)_{j\in\Z})\right)\leq \lambda^{\left\lfloor \frac q p\right\rfloor},$ we conclude that
$$
\Lambda_2^{q}(\eps,h_\eps)=\left|\E\left(h_\eps(Y_{-q},\ldots,Y_{q})\right)-\E\left(h_\eps((Y_j)_{j\in\Z})\right) \right|\leq w_f\left(\lambda^{\left\lfloor \frac q p\right\rfloor}\right).
$$
\end{proof}

\subsection{Large deviations for specific functionals $f$}
\label{ssec:functionals}

Here we show how we can use appropriately chosen cluster functionals to derive different types of large deviations statements from the general result stated in Theorem~\ref{thm:main}. As noted above, we could have also considered other functionals, such as those associated to the ruin probabilities in \cite[Section~4.2.2]{MW16}, but we give these two applications in the interests of brevity.

\subsubsection{The sum case}
\label{sssec:sum}
We start by the classical case of the sum of heavy tailed random vectors. We take the functional
$
f:\tilde l_0\longrightarrow \R,
$
given by
\[
f(\tilde{\mathbf x})=\I_{\left\{\left|\sum_{i}
x_i\I_{\{x_i>\eps\}}\right|>\delta\right\}}.
\]
Observe that if $\|\tilde{\mathbf x}\|_\infty=0$, then $f(\tilde{\mathbf x})=0$. Note also that $f(\tilde{\mathbf x})=f_\eps(\tilde{\mathbf x})$ and we are in condition of applying Theorem~\ref{thm:main} to obtain:
\begin{equation}
\label{eq:main-term}
\left|\frac{\mu\left(\left|\sum_{i=0}^{r_n} X_i\I_{\left\{|X_i|>\eps a_n\right\}}\right|>(1-\delta) a_n\right)}{r_n \mu\left(\left|X_0\right|>a_n\right)}-\Im_1\left(\theta, \tilde{\mathbf Q}, \eps,\delta\right)\right|\longrightarrow0,
\end{equation}
where
\begin{equation}
\label{def:I_1}
\Im_1\left(\theta, \tilde{\mathbf Q}, \eps,\delta\right)=\theta\int_0^{+\infty} \p_{\tilde{\mathbf Q}}\left(\left|\sum_{i \in \Z} y Q_i\I_{\left\{y|Q_i|>\eps \right\}}\right| >(1-\delta)\right) \alpha y^{-\alpha-1} d y
\end{equation}
Now, to recover a multivariate large deviation result for the sums, namely, to estimate 
$$\frac{\mu\left(\left|\sum_{i=0}^{r_n} X_i\right|>a_n\right)}{r_n \mu\left(\left|X_0\right|>a_n\right)},$$ 
we follow the classical approach already used in \cite[Section~4]{DH95} and introduce the vanishing-small-values condition, necessary for the case $1\leq\alpha <2$:
\begin{equation}
\label{eq:small-value-condition}
\lim _{\eps \to 0} \limsup _{n \to\infty} \frac{\mu\left(\left|\sum_{i=0}^{r_n} X_i  \I_{\left\{|X_i|\leq\eps a_n\right\}}\right| >\gamma a_n\right)}{r_n \mu\left(\left|X_0\right|>a_n\right)}=0,\quad\text{for all}\quad \gamma>0.
\end{equation}
Note that, as usual, one can use Chebyshev's inequality and Karamata's Theorem to show that \eqref{eq:small-value-condition} holds for $0<\alpha<1$ (see for example \cite[Section~5.3]{MW16}).
\begin{theorem}
\label{thm:LD-sum}
Let $\X_0,\X_1, \ldots$ be a dynamically defined stationary stochastic process as in \eqref{eq:dyn-stoch-proc}, which is regularly varying, namely, \eqref{rv-x0} holds for some $0<\alpha<2$. Assume that Condition \ref{cond:CT} holds and that both the Extremal Index and the tail process are well defined and that condition \eqref{eq:small-value-condition} holds, then
\begin{equation}
\label{eq:LD-sums}
\lim_{n\to\infty}\frac{\mu\left(\left|\sum_{i=0}^{r_n} X_i\right|>a_n\right)}{r_n \mu\left(\left|X_0\right|>a_n\right)}=\lim_{\eps\to0}\Im_1\left(\theta, \tilde{\mathbf Q}, \eps,1\right).
\end{equation}
\end{theorem}
\begin{proof}
To see this, we observe that by \cite[Lemma~4.1]{DH95} then 
$$
\left|\frac{\mu\left(\left|\sum_{i=0}^{r_n} X_i\right|>a_n\right)}{r_n \mu\left(\left|X_0\right|>a_n\right)}-\frac{\mu\left(\left|\sum_{i=0}^{r_n} X_i\I_{\left\{|X_i|>\eps a_n\right\}}\right|>(1\!\sminus\delta) a_n\right)}{r_n \mu\left(\left|X_0\right|>a_n\right)}\right|\leq \frac{\mu\left(\left|\sum_{i=0}^{r_n} X_i  \I_{\left\{|X_i|\leq\eps a_n\right\}}\right| >\delta a_n\right)}{r_n \mu\left(\left|X_0\right|>a_n\right)},
$$
which on account the vanishing-small-value-condition \eqref{eq:small-value-condition} goes to zero; moreover, we note that 
\begin{align*}
\lim_{\delta\to0}\lim_{\eps\to0}\Im_1\left(\theta, \tilde{\mathbf Q}, \eps,\delta\right)&=\lim_{\delta\to0}(1\!\sminus\delta)^{-\alpha}\lim_{\eps\to0}\Im_1\left(\theta, \tilde{\mathbf Q}, \eps,1\right)=\lim_{\eps\to0}\Im_1\left(\theta, \tilde{\mathbf Q}, \eps,1\right),
\end{align*}
which, together with \eqref{eq:main-term}, finally, allows us to establish \eqref{eq:LD-sums}. The existence and finiteness of the limit on the right hand side of \eqref{eq:LD-sums} follows from \eqref{eq:small-value-condition} as mentioned in the proof of \cite[Theorem~4.3]{DH95}. 
\end{proof}

\subsubsection{Suprema of random walk}

\label{sssec:ranwalk}

We consider the supremum of a random walk in $\R^d$ for which we take the functional
$
f:\tilde l_0\longrightarrow \R,
$
given by
\[
f(\tilde{\mathbf x})=\I_{\left\{\sup_{m\in\Z}\left|\sum_{i=-\infty}^{m-1}
x_i\I_{\{x_i>\eps\}}\right|>(1\pm\delta)\right\}}.
\]
As before, $\|\tilde{\mathbf x}\|_\infty=0$ implies that $f(\tilde{\mathbf x})=0$. Again, we have $f(\tilde{\mathbf x})=f_\eps(\tilde{\mathbf x})$ and we are in condition of applying Theorem~\ref{thm:main} to obtain:
\begin{equation}
\left|\frac{\mu\left(\sup_{m=1,\ldots,r_n}\left|\sum_{i=0}^{m} X_i\I_{\left\{|X_i|>\eps a_n\right\}}\right|>(1\pm\delta) a_n\right)}{r_n \mu\left(\left|X_0\right|>a_n\right)}-\Im_2\left(\theta, \tilde{\mathbf Q}, \eps,\delta\right)\right|\longrightarrow0,
\end{equation}
where
$$
\Im_2\left(\theta, \tilde{\mathbf Q}, \eps,\delta\right)=\theta\int_0^{+\infty} \p_{\tilde{\mathbf Q}}\left(\sup_{m\in\Z}\left|\sum_{i=-\infty }^m y Q_i\I_{\left\{y|Q_i|>\eps \right\}}\right| >(1\pm\delta)\right) \alpha y^{-\alpha-1} d y
$$
This time, we want to obtain a multivariate large deviation result for the suprema of the sums, which means that we need to estimate 
$$\frac{\mu\left(\sup_{m=1,\ldots,r_n}\left|\sum_{i=0}^{m} X_i\right|>a_n\right)}{r_n \mu\left(\left|X_0\right|>a_n\right)},$$ 
for which we adapt the vanishing-small-values condition, necessary for the case $1\leq\alpha <2$:
\begin{equation}
\label{eq:small-value-condition-2}
\lim _{\eps \to 0} \limsup _{n \to\infty} \frac{\mu\left(\sup_{m=1,\ldots,r_n}\left|\sum_{i=0}^{m} X_i  \I_{\left\{|X_i|\leq\eps a_n\right\}}\right| >\gamma a_n\right)}{r_n \mu\left(\left|X_0\right|>a_n\right)}=0,\quad\text{for all}\quad \gamma>0.
\end{equation}
As before, one can show that \eqref{eq:small-value-condition-2} holds for $0<\alpha<1$.
\begin{theorem}
\label{thm:LD-sup-sum}
Let $\X_0,\X_1, \ldots$ be a dynamically defined stationary stochastic process as in \eqref{eq:dyn-stoch-proc}, which is regularly varying, namely, \eqref{rv-x0} holds for some $0<\alpha<2$. Assume that Condition \ref{cond:CT} holds and that both the Extremal Index and the tail process are well defined and that condition \eqref{eq:small-value-condition-2} holds, then
\begin{equation}
\label{eq:LD-sup-sums}
\lim_{n\to\infty}\frac{\mu\left(\sup_{m=1,\ldots,r_n}\left|\sum_{i=0}^{m} X_i\right|>a_n\right)}{r_n \mu\left(\left|X_0\right|>a_n\right)}=\lim_{\eps\to0}\Im_2\left(\theta, \tilde{\mathbf Q}, \eps,1\right).
\end{equation}
\end{theorem}
\begin{proof}
The argument follows as in Section~\ref{sssec:sum}, after observing that
\begin{multline*}
\mu\left(\sup_{m=1,\ldots,r_n}\left|\sum_{i=0}^{m} X_i\I_{\left\{|X_i|>\eps a_n\right\}}\right|>(1+\delta) a_n\right)-\mu\left(\sup_{m=1,\ldots,r_n}\left|\sum_{i=0}^{m} X_i\I_{\left\{|X_i|\leq\eps a_n\right\}}\right|>\delta a_n\right)\\
\leq \mu\left(\sup_{m=1,\ldots,r_n}\left|\sum_{i=0}^{m} X_i\right|>a_n\right)\leq \\
\mu\left(\sup_{m=1,\ldots,r_n}\left|\sum_{i=0}^{m} X_i\I_{\left\{|X_i|>\eps a_n\right\}}\right|>(1-\delta) a_n\right)+\mu\left(\sup_{m=1,\ldots,r_n}\left|\sum_{i=0}^{m} X_i\I_{\left\{|X_i|\leq\eps a_n\right\}}\right|>\delta a_n\right).
\end{multline*}
\end{proof}
\section{Applications to dynamical examples} 

Here we give applications of our results, focussing on Theorem \ref{thm:dyn_app}, to particular dynamical systems examples.  We start with some very specific settings where our observable is maximised at a single periodic point for the doubling map, then give an example of some `overshooting' behaviour for a periodic cycle for the tripling map seen in  \cite[Example~2.7]{FFT25}.  Our final example of uniformly hyperbolic interval maps is to show how Theorem \ref{thm:dyn_app} applies in the case of the Gauss map with observable maximised at a periodic point.  These examples all suppose $0<\alpha<1$ to avoid dealing with the small jumps condition, but in Section~\ref{sssec:alphabig} we use results of  \cite{CNT25} to show how these can be extended to the $1<\alpha<2$ case.  We then deal with two non-uniformly hyperbolic examples: firstly a class of quadratic interval maps, where we focus on applications of Theorem~\ref{thm:main}, since for example we don't have such good control on densities of the acip (see below); and secondly we more directly apply Theorem~\ref{thm:dyn_app} to intermittent maps using a form of inducing argument to control some of the terms.  We anticipate that this may be a useful technique in a wider range of applications.

\subsection{Uniformly hyperbolic interval maps}

Here we will give some examples of interval maps and show how our results apply.  We note that we could apply Theorem~\ref{thm:main} to Rycklik maps, see \cite{R83} or \cite[Section 4.1]{FFT12} for examples: these are maps $T$ with measures $\mu$ which are equilibrium states for certain potentials $\phi$.  For simplicity here we will only consider acips $\mu$ (here $\phi=-\log |DT|$), which means we are often in the setting of Theorem~\ref{thm:dyn_app}.  We will simplify further by assuming a Markov structure: denoting Lebesgue measure by $m$, we say that $([0, 1], T, \mu)$ is \emph{Gibbs-Markov} if there is an at most countable partition mod $m$ of $[0, 1]$ into intervals $P\in \P$ such that

\begin{itemize}
\item there is $\eta>0$ such that for each $P\in \P$,  $T:P\to T(P)$ is a $C^{1+\eta}$ diffeomorphism and $T(P)$ is a union of elements of $\P$;
\item $\inf_{P\in \P}m(TP)>0$;
\item there exists $\lambda>1$ such that $|DT(x)|\ge\lambda$ for all $x\in \cup_{P\in \P}P$;
\item there exist $\gamma\in (0, 1)$ and $C>0$ such that, calling elements of $\bigvee_{i=0}^{n-1}T^{-i}\P$ \emph{$n$-cylinders}, if $x, y$ are in the same $n$-cylinder then $\left|\frac{DT(x)}{DT(y)}-1\right|\le C\gamma^n$.
\end{itemize}

It is known that these systems have exponential decay of correlations for $BV$ against $L^1$ and that the density of $\mu$ is sufficiently regular that \eqref{eq:density} holds  which means we can apply Theorems~\ref{thm:main} and \ref{thm:dyn_app}, as shown below.

\subsubsection{\textbf{The Doubling Map}}
We verify the assumptions of Theorem \ref{thm:dyn_app} for the doubling map,
\[T:[0,1]\to [0,1], \qquad T(x):=2x \mod 1, \]
which, for $\mu$ Lebesgue measure, is clearly Gibbs-Markov.

Let \(\zeta\in [0,1]\) be a periodic point, \(T^p(\zeta)=\zeta\) of prime period \(p\). Since \(DT^p(\zeta)=2^p\), 
\[T^p(x)-\zeta=2^p(x-\zeta)\]
on the local branch containing the period point \(\zeta\). This verifies \eqref{eq:Taylor} with \(h_1=0\) for arbitrary \(\beta>0\).

\noindent Since Lebesgue measure is invariant, \(\rho(x)=1\) and 
\(\rho(x)-\rho(\zeta)=0.\)
Thus, \eqref{eq:density} is satisfied with \(h_2=0\) for arbitrary \(\eta>0\).

Let the observable be \(\Psi:(0,1)\to \mathbb{R}\), \(\Psi(x)=\left|x-\zeta\right|^{-\frac{1}{\alpha}}\)
maximized on the periodic point \(\zeta\in (0,1)\) introduced above. This observable is given by \eqref{eq:particular-observable} with \eqref{eq:g-shape} taking as \(g(y)=y^{-\frac{1}{\alpha}}\).

\noindent Taking \(\mathcal C_1=BV\), it is known that \(T\) admits an exponential decay of correlations against \(\mathcal C_2=L^1(\mu)\). Fix \(u>0\). Since \(\zeta\in (0,1)\) has prime period \(p\) and \(A_n^{(0)}\) shrinks to \(\zeta\), there exists \(N(u)\in \mathbb N\), such that for all \(n\ge N(u)\), \(A_n^{(0)}(u)\cap T^{-j}\left(A_n^{(0)}(u)\right)=\emptyset\) for all \(0<j<p\), and
\[A_n^{(p)}(u)=A_n^{(0)}(u)\backslash T^{-p}\left(A_n^{(0)}(u)\right).\]
Moreover, \(A_n^{(0)}(u)=B_{g^{-1}(ua_n)}(\zeta)\). Since the inverse branch contracts by \(2^{-p}\), 
\[A_n^{(0)}(u)\cap T^{-p}\left(A_n^{(0)}(u)\right)=B_{(ua_n)^{-\alpha}2^{-p}}(\zeta).\]
Thus,
\[A_n^{(p)}(u)=\left(\zeta-(ua_n)^{-\alpha}, \zeta-(ua_n)^{-\alpha}2^{-p} \right]\cup\left[\zeta+(ua_n)^{-\alpha}2^{-p}, \zeta+(ua_n)^{-\alpha} \right)\]
is a union of two disjoint intervals. Hence, there exists a constant \(C_{\mathcal C_1}=4\) such that 
\begin{equation}\label{sup_BV_norm}
  \limsup_{n\to \infty}\|\mathbb{1}_{A_n^{(p)}(u)}\|_{BV}\leq C_{\mathcal C_1}.  
\end{equation}

For \(\zeta\in\{0,1\}\); a boundary point, \(A_n^{(0)}(u)\) is one sided, and thus \(A_n^{(1)}(u)\) is an interval. 

Therefore, the conclusion of Theorem \ref{thm:dyn_app} follows. In particular, in this case we have
\[\theta=1-2^{-p}, \quad Q_{ip}=2^{-\frac{ip}{\alpha}}, \quad i\geq 0 \quad \text{and} \quad Q_j=0 \quad \forall j\notin p\mathbb{N}_0.\]

We also compute the constants $\lim_{\eps\to0}\Im_1\left(\theta, \tilde{\mathbf Q}, \eps,1\right)$ and $\lim_{\eps\to0}\Im_2\left(\theta, \tilde{\mathbf Q}, \eps,1\right)$ appearing in the precise large deviations formulae \eqref{eq:LD-sums} and \eqref{eq:LD-sup-sums} for the random walk and the supremum of a random walk associated to the stochastic processes arising from this concrete system, where we assume that $\alpha<1$ so that the vanishing-small-values conditions hold trivially.  
See below for the case $1<\alpha<2$.

Let $\chi=(1-\theta)^{1/\alpha}=2^{-p/\alpha}$ and note that
\begin{align*}
\left|\sum_{i \in \Z} y Q_i\I_{\left\{y|Q_i|>\eps \right\}}\right|=y\sum_{j=0}^{k(\eps)} \chi^j= \sup_{m\in\Z}\left|\sum_{i=-\infty}^m y Q_i\I_{\left\{y|Q_i|>\eps \right\}}\right|, 
\end{align*}
where $k(\eps)$ is such that $y\chi^{k(\eps)}>\eps\geq y\chi^{k(\eps)+1}$. Then, $y\sum_{j=0}^{k(\eps)} \chi^j>1$ implies that  
$y>\frac{1-\chi}{1-\chi^{k(\eps)+1}}$ and, therefore,
\begin{align*}
\Im_1\left(\theta, \tilde{\mathbf Q},\eps,1\right)=\Im_2\left(\theta, \tilde{\mathbf Q},\eps,1\right)&=\theta\int_{\frac{1-\chi}{1-\chi^{k(\eps)+1}}}^{+\infty}\alpha y^{-\alpha-1}\;dy=\theta\left(\frac{1-\chi}{1-\chi^{k(\eps)+1}}\right)^{-\alpha}\\
&\xrightarrow[\eps\to0]{}\frac{\theta}{(1-\chi)^\alpha}=\frac{1-2^{-p}}{\left(1-2^{-p/\alpha}\right)^\alpha}.
\end{align*}

\subsubsection{\textbf{The tripling map}}

We consider the example analysed in \cite[Example~2.7]{FFT25}, where the clustering has an oscillatory behaviour which causes overshooting in the excursions associated to jumps of the limiting L\'evy process for the random walk. The system is $T\colon[0,1]\to[0,1]$, where $T(x)=3x\mod 1$ and the observable is 
$$\Psi(x)=\left|x-1/8\right|^{-2}+\left|x-3/8\right|^{-2}.$$
Note that $T(1/8)=3/8$ and $T(3/8)=1/8$. Moreover, this system preserves Lebesgue measure and is Gibbs-Markov, so we can apply Theorem~\ref{thm:dyn_app}. 

As already observed in \cite[Example~2.7]{FFT25}, in this case $\alpha=1/2$, the extremal index is $\theta=2/3$ and 
$$
Q_i=E(-9)^{-j}, \quad i\geq0\quad \text{and}\quad Q_i=0,\quad i<0,
$$
where $E$ is a random variable such that $\p(E=1)=1/2=\p(E=-1)$.

We compute $\lim_{\eps\to0}\Im_1\left(\theta, \tilde{\mathbf Q}, \eps,1\right)$ and $\lim_{\eps\to0}\Im_2\left(\theta, \tilde{\mathbf Q}, \eps,1\right)$ for this case, as well. Recall that $\alpha=1/2<1$ and, therefore, the vanishing-small-values conditions  \eqref{eq:small-value-condition} and \eqref{eq:small-value-condition-2} hold.

Observe that
\begin{align*}
\left|\sum_{i \in \Z} y Q_i\I_{\left\{y|Q_i|>\eps \right\}}\right|=|E|y\sum_{j=0}^{k(\eps)} (-1)^j 9^{-j} 
\end{align*}
where $k(\eps)$ is such that $y9^{-k(\eps)}>\eps\geq y9^{-k(\eps)-1}$. Then, $y\sum_{j=0}^{k(\eps)} (-1)^j 9^{-j} >1$ implies that  
$y>\frac{1+1/9}{1-(-9)^{-k(\eps)-1}}$ and, therefore,
\begin{align*}
\Im_1\left(\theta, \tilde{\mathbf Q},\eps,1\right)&=\theta\int_{\frac{1+1/9}{1-(-9)^{-k(\eps)-1}}}^{+\infty}\alpha y^{-\alpha-1}\;dy=\theta\left(\frac{1+1/9}{1-(-9)^{-k(\eps)-1}}\right)^{-\alpha}\\
&\xrightarrow[\eps\to0]{}\frac{\theta}{(1+1/9)^\alpha}=\frac{\sqrt{10}}{5}.
\end{align*}

On the other hand, since 
$
\sup_{m\in\Z}\left|\sum_{i=-\infty}^m y Q_i\I_{\left\{y|Q_i|>\eps \right\}}\right|=y, 
$
then $\Im_2\left(\theta, \tilde{\mathbf Q},\eps,1\right)=\theta$.

\subsubsection{\textbf{Gauss Maps with Clustering}}

We verify the assumptions of Theorem \ref{thm:dyn_app} for the Gauss map,
\[T:[0,1]\to [0,1], \qquad T(x):=\left\{\frac1x\right\}\]
for \(x\in (0,1]\) and \(T(0)=0\). It admits an invariant probability measure 
\[
d\mu(x)=\rho(x)dx, \qquad \rho(x)=\frac{1}{(\log 2) (x+1)}.
\]
Let \(\zeta\in (0,1)\) be a periodic point, \(T^p(\zeta)=\zeta\) of prime period \(p\). On each Gauss branch, 
\[T'(x)=-\frac{1}{x^2} \quad \text{and hence} \quad DT_\zeta^p=(-1)^p\prod_{j=0}^{p-1}(T^j\zeta)^{-2}.\]
In particular, \(|DT_\zeta^p|>1\), and thus \(\zeta\) is repelling periodic. 

\noindent Since the periodic orbit of \(\zeta\) does not meet the discontinuity set \(\left\{\frac{1}{m}: m\in \mathbb{N}\right\}\), there exists a neighbourhood \(U\) of \(\zeta\) contained in a single $p-$cylinder on which \(T^p\) is \(C^{\infty}\). Applying Taylor's theorem to \(T^p_{|U}\), we have that \eqref{eq:Taylor} holds with \(\eta=1\).

\noindent The density is differentiable with \[\rho'(x)=\dfrac{1}{(\log 2)(1+x)^2}.\]
Define \(h_2(x-\zeta)=\rho(x)-\rho(\zeta).\) By the Mean Value Theorem, \eqref{eq:density} is satisfied with \(\beta=1\).

\noindent Let the observable be \(\Psi:(0,1)\to \mathbb{R}\),
\[\Psi(x)=\left|x-\zeta\right|^{-\frac{1}{\alpha}}\dfrac{x-\zeta}{\left|x-\zeta\right|}, \qquad \text{ so that }\qquad  |\Psi(x)|=\left|x-\zeta\right|^{-\frac{1}{\alpha}}.\]
 This observable is given by \eqref{eq:particular-observable} with \eqref{eq:g-shape} taking as \(g(y)=y^{-\frac{1}{\alpha}}\).

While there is a point where $DT=1$, this map nevertheless can be shown to satisfy the conclusions we draw for Gibbs-Markov systems.
Fix \(u>0\). Since \(\zeta\in (0,1)\) has prime period \(p\) and \(A_n^{(0)}\) shrinks to \(\zeta\), there exists \(N(u)\in \mathbb N\), such that for all \(n\ge N(u)\), \(A_n^{(0)}(u)\cap T^{-j}A_n^{(0)}(u)=\emptyset\) for all \(0<j<p\), and
\(A_n^{(p)}(u)=A_n^{(0)}(u)\backslash T^{-p}A_n^{(0)}(u).\)
Moreover, \(A_n^{(0)}(u)=B_{g^{-1}(ua_n)}(\zeta)=B_{(ua_n)^{-\alpha}}(\zeta)\). 

\noindent Let \(F=(T^p|_U)^{-1}\) be the local inverse branch through \(\zeta\), so that \(F(\zeta)=\zeta\). Since \(\zeta\) is repelling \(F'(\zeta)=1/|DT_{\zeta}^p|<1\), \(F\left(A_n^{(0)}(u)\right)\subsetneq A_n^{(0)}(u)\),  for all \(n>N(u)\) and so   \(A_n^{(0)}(u)\cap T^{-p}A_n^{(0)}(u)=F\left(A_n^{(0)}(u)\right).\)

Since \(F\left(A_n^{(0)}(u)\right)\) is an interval containing \(\zeta\), we write \(F\left(A_n^{(0)}(u)\right)=(\zeta-\delta_n^-(u),\zeta+\delta_n^+(u))\) with \(0<\delta_n^\pm(u)<(ua_n)^{-\alpha}.\)
Hence, \[A_n^{(p)}(u)=\left(\zeta-(ua_n)^{-\alpha}, \zeta-\delta_n^-(u) \right]\cup\left[\zeta+\delta_n^+(u), \zeta+(ua_n)^{-\alpha} \right)\]
is a union of two disjoint intervals. 

Hence, there exists a constant \(C_{C_1}\) such that 
\(\limsup_{n\to \infty}\|\mathbb{1}_{A_n^{(p)}(u)}\|_{BV}\leq C_{C_1}.\)

As \(DT_{\zeta}^{kp}=(DT_{\zeta}^k)^p\), we have by the anchored cluster shape general formula in Theorem \ref{thm:dyn_app} that
\(Q_{kp}=|DT_{\zeta}^p|^{-\frac{k}{\alpha}}\operatorname{sgn}(DT_{\zeta}^p)^k\Theta=|DT_{\zeta}^p|^{-\frac{k}{\alpha}}\operatorname{sgn}(-1)^{pk}\Theta\),  \(k\in\mathbb N_0\) and  \(Q_j=0\), for all \(j\notin p\mathbb N_0\) where \(\Theta\) is uniformly distributed in \(S^0=\{-1,1\}\).

Finally, \(\theta=1/|DT_{\zeta}^p|=1-\prod_{j=0}^{p-1}(T^j\zeta)^2\).

\subsubsection{\textbf{Dynamical Examples With $1<\alpha<2$}}
\label{sssec:alphabig}

In the case of  $1<\alpha<2$, we need to deal with the vanishing of small values condition \eqref{eq:small-value-condition}: the work of \cite{CNT25} provides arguments for a large class of dynamical systems.  We can summarise Theorem 8.1 of that paper in our context as follows.

\begin{theorem}
Suppose that $([0, 1], T,\mu)$ is a Gibbs-Markov system.  Moreover, suppose that $\Psi:[0, 1]\to [-\infty, \infty]$ is a mean zero observable in the domain of attraction of an $\alpha$-stable law for $1<\alpha<2$ and that there exists $K>0$ such that $\|\Psi\cdot \I_{|\Psi|\le t}\|_{BV}\le Kt$ for all large $t$.  Then for $X_i=X_i(x)= \Psi(T^{i}x)$, \eqref{eq:small-value-condition} holds.
\label{thm:alpha12}
\end{theorem}

In particular all the types maps and observable we consider in our examples so far (i.e., after changing $\alpha$) fit into this framework.  We note also that there are applications to the LSV maps in \cite[Section 10]{CNT25}, but we will not pursue those here.

\begin{proof}[Proof of Theorem~\ref{thm:alpha12}]
Here we outline the minor changes needed from the proof of \cite[Theorem 8.1]{CNT25} for our case.

Given $\gamma>0$, by Markov's Inequality,
\begin{align*}
\frac{\mu\left(\left|\sum_{i=0}^{r_n} X_i  \I_{\left\{|X_i|\leq\eps a_n\right\}}\right| >\gamma a_n\right)}{r_n \mu\left(\left|X_0\right|>a_n\right)}& \le \frac{\E\left(\left|\sum_{i=0}^{r_n} X_i  \I_{\left\{|X_i|\leq\eps a_n\right\}}\right|^2\right)}{\gamma^2a_n^2r_n \mu\left(\left|X_0\right|>a_n\right)}.
\end{align*}
As observed in the proof of \cite[Theorem 8.1]{CNT25}, the argument of \cite[Theorem 3]{D83} (in our case an $n$ is replaced by $r_n$, which makes things slightly better) it is sufficient to estimate the above expectation in terms of $r_n\sum_{i=1}^{r_n}\max\left\{0, \E(X_0X_j)\right\}$, so we are left to bound
$$\frac{\sum_{i=1}^{r_n}\max\left\{0, \E(X_0X_j)\right\}}{\gamma^2a_n^2\mu\left(\left|X_0\right|>a_n\right)}\lesssim \frac{n}{\gamma^2a_n^2} \sum_{i=1}^{r_n}\max\left\{0, \E(X_0X_j)\right\}$$
As in the proof of \cite[Theorem 8.1]{CNT25}, the decay of correlations, with rate  $\lambda\in (0, 1)$ for these maps imply that it is sufficient to replace $r_n$ with $\lfloor k\log n\rfloor$ above for any $k>0$.  From here on the proof is identical to the remaining part of the proof of \cite[Theorem 8.1]{CNT25}, where $X_i$ and $a_n$ here are denoted $Y_i$ and $b_n$ there.
\end{proof}

\subsection{\textbf{Non-uniformly hyperbolic maps}}

The following two examples are not uniformly hyperbolic and so need different treatment to the previous cases.  

\subsubsection{\textbf{Quadratic Maps}}

It was proved in \cite{Y92} using a parameter exclusion argument that there is a positive Lebesgue measure set of parameters $a\in (3, 4]$ such that the map $T_a(x) = ax(1-x)$ on $[0, 1]$ has an acip with exponential decay of correlations for BV against $L^\infty$.  As noted in \cite[Lemma 6]{KKP26}, this can be improved to get exponential decay of correlations against $L^1$.  This will deal with the mixing conditions required here, for example as in the proof of Theorem~\ref{thm:dyn_app} (here we do not consider rates of convergence). 

We wish to apply Theorem~\ref{thm:main} to the case of a $T_a$ as above with a periodic point $\zeta$.  We further require that the density of the acip $\mu_a$ is bounded at $\zeta$ so that we have good control on the measure of annuli etc in terms of Lebesgue measure.  A further parameter exclusion argument is used to prove \cite[Theorem 7]{FFT13}, which takes periodic points $\zeta_2$ for $T_2$ and hyperbolically extends them to $\zeta_a$ for $a$ sufficiently close to 2, in such a way that the density of the acip $\mu_a$ is bounded at $\zeta_a$.  So considering parameters $a$ which fit with \cite[Lemma 6]{KKP26} and \cite[Theorem 7]{FFT13}, we take  $\zeta_a$ as our periodic point and then set up our problem as in Theorem~\ref{thm:dyn_app} to obtain the same conclusion as in Theorem~\ref{thm:main}.  Condition \eqref{cond:CT} follows similarly to in the proof of Theorem~\ref{thm:dyn_app} (without useful rates), as does the existence and form of the extremal index.  Moreover, the existence of the tail process also follows similarly, again without useful rates: in particular we only know that the term $E_3$ decays in $n$.

\subsubsection{\textbf{Intermittent Maps (LSV)}}
Let \(0<\gamma<1\), and consider the LSV map given by \((\mathcal X, \mathcal B_{\mathcal X}, \mu, T_{\gamma})\), \(\mathcal X=[0,1]\) where
\[
T_{\gamma}:=\begin{cases}
    x(1+2^\gamma x^\gamma), &0\le x\le \frac12\\[1mm]
    2x-1,&\frac12\le x\le 1.
\end{cases}
\]
It admits an absolutely continuous invariant probability measure $\mu$, but its correlations decay only polynomially \cite{S02}. Consequently, the exponential mixing hypothesis of Theorem~\ref{thm:dyn_app} is not available for \(T_{\gamma}\). Its first-return map ($F_{\gamma}$), however, is Gibbs-Markov preserving an absolutely continuous invariant probability measure and has exponential decay of correlations for (BV) observables against $L^1$. We will verify Theorem~\ref{thm:main} for \(T_{\gamma}\), using this fact and the structure of the map. The main goal is therefore to show Condition \eqref{cond:CT}.

Let   \(Y=\left(\frac12,1\right]\) be the usual inducing domain and define the first-return time induced map \(F_{\gamma}\colon Y\to Y\), by
$
F_\gamma(x)=T_{\gamma}^{\tau(x)}(x),
$
 where \(\tau\colon Y\to \mathbb N\) is the first-return time map given by: 
$$\tau(x)=\inf\{i\geq 1 : T_{\gamma}^{i}(x)\in Y\}.$$ 
Define the sequence $(\tau_i)_{i\in\N}$ of subsequent returns to $Y$ by setting $\tau_i(x)=\sum_{j=0}^{i-1}\tau(F_\gamma^i(x))$. Also, set \(
\mu_Y(A)=\mu(A\cap Y)/\mu(Y),
\) which is invariant by $F_\gamma$. Henceforth, we will drop the index $\gamma$ in both \(F_\gamma\) and \(T_{\gamma}\).

Recall that \(F\) is Gibbs-Markov and thus, it has exponential decay of correlations for (BV) observables against \(L^1\). In the notation of Theorem \ref{thm:dyn_app}, we can take \(\mathcal C_1=BV\), \(\gamma_F=C\lambda^j\) for some $C>0$ and \(\lambda\in (0,1)\). We consider the partition $\mathcal P_0$ of $Y$ given by sets $\{x\colon \tau(x)=n\}$, for $n\in\N$, and define $\mathcal P_n=\bigvee_{i=0}^{n-1}F^{-i}\mathcal P_0$.

Let \(\zeta\in \operatorname{int}(Y)\) \footnote{We remark that, as observed in \cite{FFTV16}, we can choose a different base for the induced map, which, in the case of the LSV maps considered here, means that we can essentially cover the whole space (except for the indifferent fixed point itself).} be a repelling periodic point of prime period \(p\) under \(T\) and define  \(\Psi\colon [0,1]\to \mathbb{R}\), by 
$$\Psi(x)=\left|x-\zeta\right|^{-\frac{1}{\alpha}}\left(\frac{x-\zeta}{\left|x-\zeta\right|}\right),\quad x\in Y\backslash\{\zeta\}$$ 
(in line with \eqref{eq:particular-observable}, \eqref{eq:g-shape}). Let $\chi\colon=DT^p(\zeta)>1$. Note that there exists $p_F\leq p$ such that $F^{p_F}(\zeta)=\zeta$ and $F^j(\zeta)\neq \zeta$ for all $j<p_F$.

In order to check condition Condition \eqref{cond:CT}, we follow the argument used in the proof of Theorem~\ref{thm:dyn_app} and, letting $q>p$, we estimate $\Delta_n^{(q)}$ as in \eqref{eq:Delta-n-estimate}, which gave that 
$
\Delta^{(q)}_n(u)=\colon\sum_{i=0}^{\lfloor q/p\rfloor-1}\mathcal D_i+\mathcal H.
$

The $\mathcal H$ term is handled in the exact same way as before using the local expanding properties of $T$ at the repelling periodic point $\zeta$.

We only need to pay better attention to the $\mathcal D_i$ terms, which, as seen earlier, can be estimated by:
$$
\mathcal D_i\leq \tilde \Delta_n^{(p)}(u)\leq \sum_{j=R_n^u}^{r_n-1}\mu\left(A_n^{(p)}(u)\cap T^{-j}\left(\AO_n(u)\right)\right),
$$
where $R_n^u=\inf\{j\in\N\colon A_n^{(p)}\cap T^{-j}(A_n^{(0)})\neq\emptyset\}$.

We are then left with showing that $\lim_{n\to\infty}n  \tilde \Delta_n^{(p)}(u)=0$ in this setting. 

Let $R_n^{u,F}$ denote the induced version of $R_n^u$, \ie $R_n^{u,F}=\inf\{j\in\N\colon A_n^{(p_F)}\cap F^{-j}(A_n^{(0)})\neq\emptyset\}$. Observe that the fact that $\zeta$ is a repelling periodic point implies that both $R_n^u$ and $R_n^{u,F}$ diverge to $\infty$ when $n$ grows. 

Let $\omega\in\mathcal P_{r_n}$ and set  $N_n=N_{n}(\omega)=\sum_{i=1}^{r_n-1} \I_{Y}(T^i(x))=\max\{i\in\N\colon\tau_i(x)\leq r_n\}$ for any chosen $x\in\omega$.

Observing that for $n$ sufficiently large $\AO_n(u)\subset Y$, which means that for all $x\in \omega\in\mathcal P_{r_n}$, we have that $T^j(x)\notin \AO_n(u)$ for all $j\neq \tau_1,\ldots\tau_{N_n}$ and then it follows
\begin{align*}
\tilde \Delta_n^{(p)}(u)&\leq \sum_{j=R_n^u}^{r_n-1}\mu\left(A_n^{(p)}(u)\cap T^{-j}\left(\AO_n(u)\right)\right)=\sum_{\omega\in\mathcal P_{r_n}}\sum_{j=R_n^u}^{r_n-1}\mu\left(\omega\cap A_n^{(p)}(u)\cap T^{-j}\left(\AO_n(u)\right)\right)\\
&=\sum_{\omega\in\mathcal P_{r_n}}\sum_{j=R_n^{u,F}}^{N_n}\mu\left(\omega\cap A_n^{(p)}(u)\cap T^{-\tau_j}\left(\AO_n(u)\right)\right)\\
&\leq \sum_{j=R_n^{u,F}}^{r_n-1}\mu\left(A_n^{(p_F)}(u)\cap F^{-j}\left(\AO_n(u)\right)\right)=\mu(Y)\sum_{j=R_n^{u,F}}^{r_n-1}\mu_Y\left(A_n^{(p_F)}(u)\cap F^{-j}\left(\AO_n(u)\right)\right)
\end{align*}
Now, we use the fact that $F$ has exponential decay of correlations against $L^1$, and take $\phi=\I_{A_n^{(p_F)}(u)}$ and $\psi=\I_{\AO_n(u)}$, to obtain
\begin{align*}
n\tilde \Delta_n^{(p)}(u)
&\leq nr_n\left(\mu_Y\left(\AO_n(u)\right)\right)^2+Cn\mu_Y\left(\AO_n(u)\right)\sum_{j=R_n^{u,F}}^{r_n-1}\lambda^j\xrightarrow[n\to\infty]{}0.
\end{align*}
This establishes Condition~\eqref{cond:CT} for the original map $T$.

As seen in Theorem~\ref{thm:dyn_app}, the existence of the Extremal Index and of the tail process, as well as, the remaining error terms are essentially controlled by the local behaviour of the map and of the invariant measure at $\zeta$ and, therefore, with minor adjustments we can actually recover the estimates provided in that theorem.  In this direction, we observe that since the orbit of \(\zeta\) avoids the boundary points, there is a neighbourhood \(U\) of \(\zeta\) in which \(F^{p_F}=T^p\) is \(C^2\). Applying Taylor's theorem to \(F^{p_F}_{|U}\), we have that \eqref{eq:Taylor} holds with \(\eta=1\). From \cite{H04}, we know that \(\rho_Y=\frac{d\mu_Y}{dx}\) is Lipschitz on a neighbourhood of \(\zeta\) and, therefore, we have that \eqref{eq:density} on \(\rho_Y\) is satisfied with \(\beta=1\). Hence, \(\iota=\min\{\beta, \eta\}=1\).

Following, the same argument used in the proof of Theorem~\ref{thm:dyn_app} (see \eqref{eq:diff-leb} and \eqref{eq:muA_nq}),
we get that the limit defining the extremal index exists and is equal to  \(\theta=1-\chi^{-1}\).

Moreover, following the same reasoning, we are lead to \eqref{eq:tail-process-main-estimate}, which allows us to establish the existence of the tail process, which after anchoring is given by: 
\[
Q_j=\begin{cases}
    \chi^{-k/\alpha}\Theta,& j=k{p} \quad k\in \N_0,\\[1mm]
    0,&\text{otherwise},
\end{cases}
\]
where $\Theta$ takes values $\{-1,1\}$ with equal probabilities.

While $\Delta_n^{(p)}(\eps)$ and $\tilde \Delta_n^{(p)}(u)$ were already obtained above, for the remaining error terms we refer to the statement of Theorem~\ref{thm:dyn_app}, with the necessary adjustments.

 \textbf{AI statement.}  No AI was used in the preparation of this paper.

\bibliographystyle{alpha}

\bibliography{LargeDeviations-bib.bib}

@article{FFTV16,
	author = {Freitas, Ana Cristina Moreira and Freitas, Jorge Milhazes and Todd, Mike and Vaienti, Sandro},
	doi = {10.1016/j.spa.2016.05.001},
	fjournal = {Stochastic Processes and their Applications},
	issn = {0304-4149},
	journal = {Stochastic Process. Appl.},
	mrclass = {37A50 (37B20 37C25 60G10 60G55 60G70)},
	mrnumber = {3549714},
	mrreviewer = {Ivan Podvigin},
	number = {11},
	pages = {3463--3479},
	title = {Rare events for the {M}anneville-{P}omeau map},
	url = {http://dx.doi.org/10.1016/j.spa.2016.05.001},
	volume = {126},
	year = {2016}}

@article{H04,
	author = {Hu, Huyi},
	doi = {10.1017/S0143385703000671},
	fjournal = {Ergodic Theory and Dynamical Systems},
	issn = {0143-3857},
	journal = {Ergodic Theory Dynam. Systems},
	mrclass = {37E05 (37A05 37C30 37D20)},
	mrnumber = {2054191 (2005a:37064)},
	mrreviewer = {Makoto Mori},
	number = {2},
	pages = {495--524},
	title = {Decay of correlations for piecewise smooth maps with indifferent fixed points},
	url = {http://dx.doi.org/10.1017/S0143385703000671},
	volume = {24},
	year = {2004}}

@article{S02,
	author = {Sarig, Omri},
	coden = {INVMBH},
	doi = {10.1007/s00222-002-0248-5},
	fjournal = {Inventiones Mathematicae},
	issn = {0020-9910},
	journal = {Invent. Math.},
	mrclass = {37A25 (28D05 47A35)},
	mrnumber = {1946554 (2004e:37010)},
	mrreviewer = {Yves Lacroix},
	number = {3},
	pages = {629--653},
	title = {Subexponential decay of correlations},
	url = {http://dx.doi.org/10.1007/s00222-002-0248-5},
	volume = {150},
	year = {2002}}

@article{J97,
	author = {Jakubowski, Adam},
	doi = {10.1016/S0304-4149(97)00014-8},
	fjournal = {Stochastic Processes and their Applications},
	issn = {0304-4149,1879-209X},
	journal = {Stochastic Process. Appl.},
	mrclass = {60E07 (60F05 60G10)},
	mrnumber = {1454576},
	mrreviewer = {George\ L.\ O'Brien},
	number = {1},
	pages = {1--20},
	title = {Minimal conditions in {$p$}-stable limit theorems. {II}},
	url = {https://doi.org/10.1016/S0304-4149(97)00014-8},
	volume = {68},
	year = {1997}}

@article{AFF20,
	author = {Abadi, Miguel and Freitas, Ana Cristina Moreira and Freitas, Jorge Milhazes},
	doi = {10.1112/jlms.12332},
	fjournal = {Journal of the London Mathematical Society. Second Series},
	issn = {0024-6107},
	journal = {J. Lond. Math. Soc. (2)},
	mrclass = {37A50 (37A25 37B20 60G55 60G70)},
	mrnumber = {4171430},
	mrreviewer = {Sylvie Viguier-Pla},
	number = {2},
	pages = {670--694},
	title = {Dynamical counterexamples regarding the extremal index and the mean of the limiting cluster size distribution},
	url = {https://doi.org/10.1112/jlms.12332},
	volume = {102},
	year = {2020}}

@article{AFFT26,
	author = {Aimino, Romain and Freitas, Ana Cristina Moreira and Freitas, Jorge Milhazes and Todd, Mike},
	doi = {10.1088/1361-6544/ae36db},
	fjournal = {Nonlinearity},
	issn = {0951-7715,1361-6544},
	journal = {Nonlinearity},
	mrclass = {37A50 (37A25 37B20 60G70 62G32)},
	mrnumber = {5020376},
	mrreviewer = {Alef\ E.\ Sterk},
	number = {1},
	pages = {Paper No. 015023, 24pp},
	title = {Multivariate extreme values for dynamical systems},
	url = {https://doi-org.ezproxy.st-andrews.ac.uk/10.1088/1361-6544/ae36db},
	volume = {39},
	year = {2026}}

@article{AFLV11,
	arxiv = {http://arxiv.org/abs/1007.3771},
	author = {Alves, Jos{\'e} F. and Freitas, Jorge M. and Luzzatto, Stefano and Vaienti, Sandro},
	coden = {ADMTA4},
	doi = {10.1016/j.aim.2011.06.014},
	fjournal = {Advances in Mathematics},
	issn = {0001-8708},
	journal = {Adv. Math.},
	mrclass = {37Cxx (37Dxx)},
	mrnumber = {2822221},
	number = {2},
	pages = {1203--1236},
	title = {From rates of mixing to recurrence times via large deviations},
	url = {http://dx.doi.org/10.1016/j.aim.2011.06.014},
	volume = {228},
	year = {2011}}

@article{BPS18,
	author = {Basrak, Bojan and Planini\'{c}, Hrvoje and Soulier, Philippe},
	doi = {10.1007/s00440-017-0822-9},
	fjournal = {Probability Theory and Related Fields},
	issn = {0178-8051},
	journal = {Probab. Theory Related Fields},
	mrclass = {60F17 (60G52 60G55 60G70)},
	mrnumber = {3877549},
	mrreviewer = {Sreenivasan Ravi},
	number = {3-4},
	pages = {869--914},
	title = {An invariance principle for sums and record times of regularly varying stationary sequences},
	url = {https://doi.org/10.1007/s00440-017-0822-9},
	volume = {172},
	year = {2018}}

@article{BS09,
	author = {Basrak, Bojan and Segers, Johan},
	doi = {10.1016/j.spa.2008.05.004},
	fjournal = {Stochastic Processes and their Applications},
	issn = {0304-4149},
	journal = {Stochastic Process. Appl.},
	mrclass = {60F05 (60G10 60G70)},
	mrnumber = {2508565},
	mrreviewer = {Jean-Pierre Fouque},
	number = {4},
	pages = {1055--1080},
	title = {Regularly varying multivariate time series},
	url = {https://doi.org/10.1016/j.spa.2008.05.004},
	volume = {119},
	year = {2009}}

@article{CNT25,
	author = {Chen, An and Nicol, Matthew and T\"or\"ok, Andrew},
	doi = {10.1088/1361-6544/adc6e9},
	fjournal = {Nonlinearity},
	issn = {0951-7715,1361-6544},
	journal = {Nonlinearity},
	mrclass = {37A50 (60F05 60G51 60G55)},
	mrnumber = {4906160},
	number = {5},
	pages = {Paper No. 055030, 27pp},
	title = {Birkhoff sum convergence of {F}r\'echet observables to stable laws for {G}ibbs-{M}arkov systems and applications},
	url = {https://doi-org.ezproxy.st-andrews.ac.uk/10.1088/1361-6544/adc6e9},
	volume = {38},
	year = {2025}}

@article{D83,
	author = {Davis, Richard A.},
	coden = {APBYAE},
	fjournal = {The Annals of Probability},
	issn = {0091-1798},
	journal = {Ann. Probab.},
	mrclass = {60E07},
	mrnumber = {690127 (84e:60028)},
	mrreviewer = {Raoul LePage},
	number = {2},
	pages = {262--269},
	title = {Stable limits for partial sums of dependent random variables},
	volume = {11},
	year = {1983}}

@article{DH95,
	author = {Davis, Richard A. and Hsing, Tailen},
	coden = {APBYAE},
	fjournal = {The Annals of Probability},
	issn = {0091-1798},
	journal = {Ann. Probab.},
	mrclass = {60F05 (60G10 60G55)},
	mrnumber = {1334176 (96g:60031)},
	mrreviewer = {Toshio Mori},
	number = {2},
	pages = {879--917},
	title = {Point process and partial sum convergence for weakly dependent random variables with infinite variance},
	url = {http://links.jstor.org/sici?sici=0091-1798(199504)23:2<879:PPAPSC>2.0.CO;2-H&origin=MSN},
	volume = {23},
	year = {1995}}

@article{FFT12,
	author = {Freitas, Ana Cristina Moreira and Freitas, Jorge Milhazes and Todd, Mike},
	coden = {ADMTA4},
	fjournal = {Advances in Mathematics},
	issn = {0001-8708},
	journal = {Adv. Math.},
	mrclass = {60G70 (60G10)},
	mrnumber = {2970462},
	number = {5},
	pages = {2626--2665},
	title = {The extremal index, hitting time statistics and periodicity},
	volume = {231},
	year = {2012}}

@article{FFT13,
	adsurl = {http://adsabs.harvard.edu/abs/2012arXiv1204.2304M},
	archiveprefix = {arXiv},
	author = {Freitas, Ana Cristina Moreira and Freitas, Jorge Milhazes and Todd, Mike},
	eprint = {1204.2304},
	journal = {Comm. Math. Phys.},
	pages = {483-527},
	primaryclass = {math.DS},
	title = {{The compound Poisson limit ruling periodic extreme behaviour of non-uniformly hyperbolic dynamics}},
	volume = {321},
	year = 2013}

@misc{FFT25,
	arxiv = {https://arxiv.org/abs/2011.10153},
	author = {Freitas, Ana Cristina Moreira and Freitas, Jorge Milhazes and Todd, Mike},
	doi = {10.2422/2036-2145.202401_016},
	howpublished = {to appear in Annali della Scuola Normale Superiore di Pisa. Classe di Scienze.},
	title = {Enriched functional limit theorems for dynamical systems},
	year = {2025}}

@article{HV20,
	author = {Haydn, Nicolai and Vaienti, Sandro},
	doi = {10.1007/s00220-020-03795-0},
	fjournal = {Communications in Mathematical Physics},
	issn = {0010-3616},
	journal = {Comm. Math. Phys.},
	mrclass = {37A50 (37D10 60B10 60E05)},
	mrnumber = {4124984},
	mrreviewer = {Xu Zhang},
	number = {1},
	pages = {149--184},
	title = {Limiting entry and return times distribution for arbitrary null sets},
	url = {https://doi.org/10.1007/s00220-020-03795-0},
	volume = {378},
	year = {2020}}

@article{H67,
	author = {Heyde, C. C.},
	doi = {10.1214/aoms/1177698712},
	fjournal = {Annals of Mathematical Statistics},
	issn = {0003-4851},
	journal = {Ann. Math. Statist.},
	mrclass = {60.30},
	mrnumber = {221564},
	mrreviewer = {D.\ Siegmund},
	pages = {1575--1578},
	title = {On large deviation problems for sums of random variables which are not attracted to the normal law},
	url = {https://doi-org.ezproxy.st-andrews.ac.uk/10.1214/aoms/1177698712},
	volume = {38},
	year = {1967}}

@article{IT24,
	author = {Imbierski, Jonny and Terhesiu, Dalia},
	doi = {10.1142/S0219493724500230},
	fjournal = {Stochastics and Dynamics},
	issn = {0219-4937,1793-6799},
	journal = {Stoch. Dyn.},
	mrclass = {37A50 (60F10)},
	mrnumber = {4804029},
	mrreviewer = {Ivan\ Podvigin},
	number = {4},
	pages = {Paper No. 2450023, 42pp},
	title = {Stable large deviations for deterministic dynamical systems},
	url = {https://doi-org.ezproxy.st-andrews.ac.uk/10.1142/S0219493724500230},
	volume = {24},
	year = {2024}}

@article{K90,
	author = {Kifer, Yuri},
	doi = {10.2307/2001571},
	fjournal = {Transactions of the American Mathematical Society},
	issn = {0002-9947},
	journal = {Trans. Amer. Math. Soc.},
	mrclass = {60F10 (28D20 58F15)},
	mrnumber = {1025756},
	mrreviewer = {Manfred Denker},
	number = {2},
	pages = {505--524},
	title = {Large deviations in dynamical systems and stochastic processes},
	url = {https://doi.org/10.2307/2001571},
	volume = {321},
	year = {1990}}

@misc{KKP26,
	archiveprefix = {arXiv},
	arxiv = {arXiv:2608.01453},
	author = {Maxim Kirsebom and Philipp Kunde and Tomas Persson},
	eprint = {2608.01453},
	howpublished = {arXiv:2608.01453},
	primaryclass = {math.DS},
	title = {Visiting time statistics},
	url = {https://arxiv.org/abs/2608.01453},
	year = {2026}}

@article{IT26,
	author = {Imbierski, Jonny and Terhesiu, Dalia},
	doi = {10.1134/S1995080226616401},
	fjournal = {Lobachevskii Journal of Mathematics},
	issn = {1995-0802,1818-9962},
	journal = {Lobachevskii J. Math.},
	mrclass = {60F10 (60E10)},
	mrnumber = {5104576},
	number = {4},
	pages = {1546--1561},
	title = {Explicit large-deviation error bounds in the infinite-mean {$\alpha=1$} domain via characteristic-function inversion},
	url = {https://doi-org.ezproxy.st-andrews.ac.uk/10.1134/S1995080226616401},
	volume = {47},
	year = {2026}}

@book{LFFF16,
	address = {Hoboken, NJ},
	arxiv = {https://arxiv.org/abs/1605.07006},
	author = {Lucarini, Valerio and Faranda, Davide and Freitas, Ana Cristina Moreira and Freitas, Jorge Milhazes and Holland, Mark and Kuna, Tobias and Nicol, Matthew and Todd, Mike and Vaienti, Sandro},
	doi = {10.1002/9781118632321},
	isbn = {978-1-118-63219-2},
	publisher = {Wiley},
	series = {Pure and Applied Mathematics: A Wiley Series of Texts, Monographs and Tracts},
	title = {Extremes and Recurrence in Dynamical Systems},
	url = {http://eu.wiley.com/WileyCDA/WileyTitle/productCd-1118632192.html},
	year = {2016}}

@article{MN08,
	author = {Melbourne, Ian and Nicol, Matthew},
	coden = {TAMTAM},
	doi = {10.1090/S0002-9947-08-04520-0},
	fjournal = {Transactions of the American Mathematical Society},
	issn = {0002-9947},
	journal = {Trans. Amer. Math. Soc.},
	mrclass = {37D25 (37A50 37C40 37D35 60F10)},
	mrnumber = {2434305 (2009m:37086)},
	mrreviewer = {M{\'a}rio Bessa},
	number = {12},
	pages = {6661--6676},
	title = {Large deviations for nonuniformly hyperbolic systems},
	url = {http://dx.doi.org/10.1090/S0002-9947-08-04520-0},
	volume = {360},
	year = {2008}}

@article{N69,
	author = {Nagaev, A. V.},
	fjournal = {Akademija Nauk SSSR. Teorija Verojatnoste\u i\ i ee Primenenija},
	issn = {0040-361x},
	journal = {Teor. Verojatnost. i Primenen.},
	mrclass = {60.30},
	mrnumber = {247651},
	pages = {51--63},
	title = {Integral limit theorems with regard to large deviations when {C}ram\'er's condition is not satisfied. {I}},
	volume = {14},
	year = {1969}}

@article{N79,
	author = {Nagaev, S. V.},
	fjournal = {The Annals of Probability},
	issn = {0091-1798,2168-894X},
	journal = {Ann. Probab.},
	mrclass = {60F10 (60F05 60F15 60G50)},
	mrnumber = {542129},
	mrreviewer = {Werner\ Wolf},
	number = {5},
	pages = {745--789},
	title = {Large deviations of sums of independent random variables},
	url = {http://links.jstor.org.ezproxy.st-andrews.ac.uk/sici?sici=0091-1798(197910)7:5<745:LDOSOI>2.0.CO;2-S&origin=MSN},
	volume = {7},
	year = {1979}}

@article{MW13,
	author = {Mikosch, Thomas and Wintenberger, Olivier},
	doi = {10.1007/s00440-012-0445-0},
	fjournal = {Probability Theory and Related Fields},
	issn = {0178-8051,1432-2064},
	journal = {Probab. Theory Related Fields},
	mrclass = {60F10 (60G70 60J05)},
	mrnumber = {3078288},
	mrreviewer = {Konstantin\ Borovkov},
	number = {3-4},
	pages = {851--887},
	title = {Precise large deviations for dependent regularly varying sequences},
	url = {https://doi.org/10.1007/s00440-012-0445-0},
	volume = {156},
	year = {2013}}

@article{MW16,
	author = {Mikosch, Thomas and Wintenberger, Olivier},
	doi = {10.1007/s00440-015-0654-4},
	fjournal = {Probability Theory and Related Fields},
	issn = {0178-8051,1432-2064},
	journal = {Probab. Theory Related Fields},
	mrclass = {60F10 (60F05 60G10 60G70 62M10)},
	mrnumber = {3547739},
	mrreviewer = {R.\ Vasudeva},
	number = {1-2},
	pages = {233--269},
	title = {A large deviations approach to limit theory for heavy-tailed time series},
	url = {https://doi.org/10.1007/s00440-015-0654-4},
	volume = {166},
	year = {2016}}

@article{O87,
	author = {O'Brien, George L.},
	coden = {APBYAE},
	fjournal = {The Annals of Probability},
	issn = {0091-1798},
	journal = {Ann. Probab.},
	mrclass = {60G10 (60F05 60G17 60J05)},
	mrnumber = {MR877604 (88e:60042)},
	mrreviewer = {Holger Rootz{\'e}n},
	number = {1},
	pages = {281--291},
	title = {Extreme values for stationary and {M}arkov sequences},
	url = {http://links.jstor.org/sici?sici=0091-1798(198701)15:1<281:EVFSAM>2.0.CO;2-1&origin=MSN},
	volume = {15},
	year = {1987}}

@article{P97,
	author = {Perfekt, Roland},
	doi = {10.2307/1427864},
	fjournal = {Advances in Applied Probability},
	issn = {0001-8678,1475-6064},
	journal = {Adv. in Appl. Probab.},
	mrclass = {60G70 (60G10 60J05)},
	mrnumber = {1432934},
	mrreviewer = {J.\ H\"{u}sler},
	number = {1},
	pages = {138--164},
	title = {Extreme value theory for a class of {M}arkov chains with values in {$\bold R^d$}},
	url = {https://doi.org/10.2307/1427864},
	volume = {29},
	year = {1997}}

@article{RY08,
	author = {Rey-Bellet, Luc and Young, Lai-Sang},
	doi = {10.1017/S0143385707000478},
	fjournal = {Ergodic Theory and Dynamical Systems},
	issn = {0143-3857},
	journal = {Ergodic Theory Dynam. Systems},
	mrclass = {37D25 (28D99 37A50 37C30 60F10)},
	mrnumber = {2408394 (2009c:37029)},
	mrreviewer = {Ian Melbourne},
	number = {2},
	pages = {587--612},
	title = {Large deviations in non-uniformly hyperbolic dynamical systems},
	url = {http://dx.doi.org/10.1017/S0143385707000478},
	volume = {28},
	year = {2008}}

@article{R83,
	author = {Rychlik, Marek},
	coden = {SMATAZ},
	fjournal = {Polska Akademia Nauk. Instytut Matematyczny. Studia Mathematica},
	issn = {0039-3223},
	journal = {Studia Math.},
	mrclass = {28D05 (58F19)},
	mrnumber = {728198 (85h:28019)},
	mrreviewer = {Nathaniel F. G. Martin},
	number = {1},
	pages = {69--80},
	title = {Bounded variation and invariant measures},
	volume = {76},
	year = {1983}}

@article{S00,
	author = {Saussol, Beno{\^{\i}}t},
	coden = {ISJMAP},
	doi = {10.1007/BF02773219},
	fjournal = {Israel Journal of Mathematics},
	issn = {0021-2172},
	journal = {Israel J. Math.},
	mrclass = {37C40 (37A25 37A30 37C30 37D50)},
	mrnumber = {1759406 (2001e:37037)},
	mrreviewer = {M. L. Blank},
	pages = {223--248},
	title = {Absolutely continuous invariant measures for multidimensional expanding maps},
	url = {http://dx.doi.org/10.1007/BF02773219},
	volume = {116},
	year = {2000}}

@article{S92,
	author = {Smith, Richard L.},
	doi = {10.2307/3214789},
	fjournal = {Journal of Applied Probability},
	issn = {0021-9002},
	journal = {J. Appl. Probab.},
	mrclass = {60G70 (60J05 60K15)},
	mrnumber = {1147765},
	mrreviewer = {George L. O'Brien},
	number = {1},
	pages = {37--45},
	title = {The extremal index for a {M}arkov chain},
	url = {https://doi.org/10.2307/3214789},
	volume = {29},
	year = {1992}}

@article{T10,
	author = {Tyran-Kami\'nska, Marta},
	doi = {10.1142/S0219493710002942},
	fjournal = {Stochastics and Dynamics},
	issn = {0219-4937},
	journal = {Stoch. Dyn.},
	mrclass = {60G51 (28D05 60F17)},
	mrnumber = {2652889},
	number = {2},
	pages = {263--289},
	title = {Weak convergence to {L}\'evy stable processes in dynamical systems},
	url = {http://dx.doi.org/10.1142/S0219493710002942},
	volume = {10},
	year = {2010}}

@article{T10a,
	author = {Tyran-Kami\'nska, Marta},
	doi = {10.1016/j.spa.2010.05.010},
	fjournal = {Stochastic Processes and their Applications},
	issn = {0304-4149},
	journal = {Stochastic Process. Appl.},
	mrclass = {60F17 (60F05 60G51 60G55)},
	mrnumber = {2673968},
	mrreviewer = {Shai Covo},
	number = {9},
	pages = {1629--1650},
	title = {Convergence to {L}\'evy stable processes under some weak dependence conditions},
	url = {http://dx.doi.org/10.1016/j.spa.2010.05.010},
	volume = {120},
	year = {2010}}

@article{Y90,
	author = {Young, Lai-Sang},
	coden = {TAMTAM},
	doi = {10.2307/2001318},
	fjournal = {Transactions of the American Mathematical Society},
	issn = {0002-9947},
	journal = {Trans. Amer. Math. Soc.},
	mrclass = {58F11 (58F12)},
	mrnumber = {975689 (90g:58069)},
	mrreviewer = {Pawe{\l}G{\'o}ra},
	number = {2},
	pages = {525--543},
	title = {Large deviations in dynamical systems},
	url = {http://dx.doi.org/10.2307/2001318},
	volume = {318},
	year = {1990}}

@article{Y92,
	author = {Young, L.-S.},
	coden = {CMPHAY},
	fjournal = {Communications in Mathematical Physics},
	issn = {0010-3616},
	journal = {Comm. Math. Phys.},
	mrclass = {58F11},
	mrnumber = {1163671 (93j:58083)},
	mrreviewer = {Nicola{\u \i} T. A. Haydn},
	number = {1},
	pages = {123--138},
	title = {Decay of correlations for certain quadratic maps},
	url = {http://projecteuclid.org/getRecord?id=euclid.cmp/1104249979},
	volume = {146},
	year = {1992}}

\end{document}